\documentclass[10pt,a4paper]{amsart}
\usepackage[T1]{fontenc}
\ifdefined\XeTeXversion\else\usepackage[utf8]{inputenc}\fi
\usepackage{lmodern,amsmath,amssymb,amsthm,mathtools}
\usepackage[expansion=false]{microtype}
\usepackage{xcolor,tikz,needspace}
\usetikzlibrary{arrows.meta,calc,positioning,backgrounds}

\definecolor{sea}{HTML}{006C70}
\definecolor{figureaccent}{HTML}{4196A6}

\usepackage[colorlinks,linkcolor=sea,citecolor=sea,urlcolor=sea,hypertexnames=false]{hyperref}
\hypersetup{
  pdftitle={A density strengthening of the girth Ramsey theorem},
  pdfauthor={Jan Hubicka and Jaroslav Nesetril},
  pdfsubject={Structural Ramsey theory and Turan density for hypergraphs of large Berge girth},
  pdfkeywords={Girth Ramsey theorem, Turan density, uniform hypergraphs, partite construction, Berge cycles, supersaturation}
}

\newif\ifshowvalidation

\newcommand{\ValidationMarkersMargin}{\showvalidationtrue}
\ValidationMarkersMargin
\newcommand{\leanrepo}{https://github.com/janhubicka/lean-density-girth}
\newcommand{\leannew}{bec800eee3f678de43febea0f54f75832570f79e}
\newcommand{\leanverifiedat}[3]{%
  \ifshowvalidation\marginpar{\raggedright
    \href{\leanrepo/blob/#1/#2\#L#3}{%
      \textcolor{green!45!black}{\sffamily\bfseries\scriptsize Lean\,\ensuremath{\checkmark}}}}\fi}

\newtheorem{theorem}{Theorem}[section]
\newtheorem{lemma}[theorem]{Lemma}
\newtheorem{corollary}[theorem]{Corollary}
\theoremstyle{definition}
\newtheorem{definition}[theorem]{Definition}
\newtheorem{example}[theorem]{Example}
\theoremstyle{remark}
\newtheorem{remark}[theorem]{Remark}

\newcommand{\F}{\mathcal F}
\newcommand{\sA}{\mathbf A}
\newcommand{\sB}{\mathbf B}
\newcommand{\sC}{\mathbf C}
\newcommand{\sX}{\mathbf X}
\newcommand{\sP}{\mathbf P}
\newcommand{\sR}{\mathbf R}
\newcommand{\clP}{\mathcal P}
\newcommand{\RR}{\mathcal R}
\newcommand{\head}[1]{\par\smallskip\noindent\emph{#1.}\enspace}
\newcommand{\loc}{\pi_{\sP}}
\newcommand{\ind}{\mathbf1}

\DeclareMathOperator{\girth}{girth}
\DeclareMathOperator{\ex}{ex}
\DeclareMathOperator{\dens}{dens}
\DeclareMathOperator{\Aut}{Aut}

\AtBeginDocument{\lefthyphenmin=2 \righthyphenmin=2 \hyphenation{Ramsey}}

\tikzset{pt/.style={circle,fill=black,inner sep=1.6pt},
  arr/.style={-{Stealth[length=4.2pt]},draw=black,semithick},
  leg/.style={font=\footnotesize,align=center,text=black}}

\title[A density strengthening of the girth Ramsey theorem]
      {A density strengthening\\of the girth Ramsey theorem}
\author[J. Hubi\v cka]{Jan Hubi\v cka}
\address{Department of Applied Mathematics (KAM), Charles University,
Malostransk\'e n\'am\v est\'i 25, 118 00 Praha 1, Czech Republic}
\email{hubicka@kam.mff.cuni.cz}
\author[J. Ne\v set\v ril]{Jaroslav Ne\v set\v ril}
\address{Computer Science Institute of Charles University (IUUK),
Malostransk\'e n\'am\v est\'i 25, 118 00 Praha 1, Czech Republic}
\email{nesetril@iuuk.mff.cuni.cz}
\thanks{A \href{\leanrepo/tree/\leannew}{Lean 4 formalization} verifies
the main theorems, the transfer and localization lemmas, the strict
Tur\'an-density bound, the convex profile and partite supersaturation
corollaries, the loose-cycle and even-cycle examples, and the optimality of
the supersaturation exponent, including the transfer of real exponents. It
follows the test-chain proof presented here.}

\begin{document}

\begin{abstract}
We give a short proof of a density strengthening of the girth Ramsey
theorem of Reiher and R\"odl for edge colourings of uniform hypergraphs,
using a new construction based on local modifications.
Let $k\ge2$ and $g\ge2$ be integers, and let $\sB$ be a finite
$k$-uniform hypergraph with at least one edge and Berge girth greater
than $g$. For every $\pi(\sB)<\alpha\le1$, where $\pi(\sB)$ is its Tur\'an density,
and every integer $r\ge1$, we
construct a finite $k$-uniform hypergraph $\sC$ with at least one edge
and Berge girth greater than $g$ that is $r$-Ramsey for $\sB$ and in
which every set of at least $\alpha|E_{\sC}|$ edges contains a copy of
$\sB$ in $\sC$.
\end{abstract}
\maketitle

\section{Introduction}\label{sec:intro}

In 1959 Erd\H os~\cite{Erd59} proved that graphs may have
simultaneously arbitrarily large girth and chromatic number.
Erd\H os and Hajnal~\cite{EH66} extended this result in 1966 to
$k$-uniform hypergraphs for every $k\ge2$. Equivalently, for
any prescribed number of colours and lower bound on the girth,
there is a hypergraph of the given uniformity in which every
vertex colouring with that number of colours yields a
monochromatic edge.

A natural generalisation is to seek a monochromatic copy of a
prescribed graph rather than just an edge. Ne\v set\v ril and
R\"odl~\cite{NR76} showed that for every finite family of
$2$-connected forbidden graphs, the class of graphs omitting
these as subgraphs has the vertex-colouring Ramsey property.
In particular, given a graph $\sB$ of girth greater than $g$
and a number $r$ of colours, one can find a graph $\sC$ of
girth greater than $g$ such that every $r$-colouring of its
vertices yields an induced monochromatic copy of $\sB$.
They also established corresponding vertex-colouring results
for hypergraphs and relational structures.

For edge colourings, the problem of preserving girth remained
open long after the induced Ramsey theorem~\cite{NR77}.
Among the partial results were the odd-girth theorem of
Ne\v set\v ril and R\"odl~\cite{NRodd}, their work on sparse Ramsey
hypergraphs~\cite{NR81,NR84,NR87}, and the results for cycles obtained
by R\"odl and Ruci\'nski~\cite{RR95}. See~\cite{HK,ReiherSurvey}
for historical accounts. Reiher and R\"odl~\cite{RR} resolved
the general problem and obtained a substantially stronger
description of the local structure of Ramsey hypergraphs.
We give a short proof of the girth Ramsey theorem, even with the
additional path-closure condition. Our proof starts with a Ramsey hypergraph
and modifies it locally, preserving its Ramsey property while imposing
girth and path closure.

All hypergraphs are finite, simple, and
$k$-uniform ($k\ge2$). Write $\sX=(X,E_{\sX})$ for a $k$-uniform
hypergraph with vertex set $X$ and edge set
$E_{\sX}\subseteq\binom{X}{k}$, and identify each integer $n\ge0$
with $\{0,\ldots,n-1\}$.
An \emph{$r$-colouring} of $E_{\sC}$ is a map $\chi\colon E_{\sC}\to r$;
a subhypergraph $\sB'\subseteq\sC$ is \emph{monochromatic} if $\chi$ is
constant on $E_{\sB'}$.

A \emph{Berge path} of length $j\ge1$ in $\sX$ is a sequence
$x_0,e_1,x_1,\ldots,e_j,x_j$ of distinct vertices and distinct edges
with $x_{i-1},x_i\in e_i$ for $1\le i\le j$. A \emph{Berge cycle} is
defined similarly, with $j\ge2$ and $x_0=x_j$ as its only repetition. We
refer to these as paths and cycles. The \emph{girth} $\girth(\sX)$ is
the least length of a cycle in $\sX$, or $\infty$ if there are none.
Thus a hypergraph is \emph{linear} if and only if its girth exceeds two,
that is, distinct edges meet in at most one vertex.

For an integer $s\ge1$, a subhypergraph $\sB'\subseteq\sC$ is
\emph{$s$-closed} in $\sC$ if every path in $\sC$ of length at most $s$
with both endpoints in $B'$ has all its edges in $E_{\sB'}$. It is
\emph{strongly induced} in $\sC$ if every edge of $\sC$ meets $B'$ in
a subset of some edge of $\sB'$, or in the empty set
(see~\cite[Definition~3.1]{RR}).

\begin{theorem}[R\"odl--Reiher girth Ramsey theorem {\cite[Theorem~1.7, Lemma~13.3]{RR}}]\label{ramsey}
Let $k\ge2$, $g\ge2$, and $r\ge1$ be integers, and let $\sB$ be a
$k$-uniform hypergraph with $\girth(\sB)>g$. There exists a
$k$-uniform hypergraph $\sC$ with $\girth(\sC)>g$ such that every
$r$-colouring of $E_{\sC}$ yields a monochromatic $(g-1)$-closed
and strongly induced copy of $\sB$ in $\sC$.\leanverifiedat{\leannew}{ShortGirth/RamseyTheorem.lean}{98}
\end{theorem}

This implies the edge-colouring assertion of
Reiher and R\"odl~\cite[Theorem~1.4]{RR}. In particular,
if $\girth(\sB)=d<\infty$ with $d\ge3$, setting $g=d-1$ gives
a Ramsey hypergraph of girth exactly $d$.

Our main result is a density strengthening of Theorem~\ref{ramsey}.
We seek a Ramsey hypergraph in which every sufficiently dense
set of edges contains a copy of $\sB$ in $\sC$. The optimal threshold
is determined by the corresponding extremal problem in complete
hypergraphs.

For a $k$-uniform hypergraph $\sB$ with $E_{\sB}\ne\varnothing$ and an
integer $n\ge k$, write $\ex(n,\sB)$ for the maximum number of edges in
a $\sB$-free $k$-uniform hypergraph on $n$ vertices (one containing no
subhypergraph isomorphic to $\sB$). Its \emph{Tur\'an density} is
\[
  \pi(\sB)=\inf_{n\ge k}\frac{\ex(n,\sB)}{\binom{n}{k}}.
\]
For a $k$-uniform hypergraph $\sC$ with $E_{\sC}\ne\varnothing$, the
\emph{relative density} of a set $D\subseteq E_{\sC}$ is
$\dens_{\sC}(D)=|D|/|E_{\sC}|$.

\begin{theorem}[Density strengthening]\label{main}
Let $k\ge2$, $g\ge2$, and $r\ge1$ be integers, and let $\sB$ be a
$k$-uniform hypergraph with $E_{\sB}\ne\varnothing$ and
$\girth(\sB)>g$. For every real number $\alpha$ with
$\pi(\sB)<\alpha\le1$ there exists a $k$-uniform hypergraph $\sC$
with $E_{\sC}\ne\varnothing$ and $\girth(\sC)>g$ such that
\begin{enumerate}
\item every $r$-colouring of $E_{\sC}$ yields a monochromatic
$(g-1)$-closed and strongly induced copy of $\sB$ in $\sC$, and
\item every subset $D\subseteq E_{\sC}$ with
$|D|\ge\alpha|E_{\sC}|$ contains all the edges of a $(g-1)$-closed
and strongly induced copy of $\sB$ in $\sC$.
\end{enumerate}
\leanverifiedat{\leannew}{ShortGirth/DensityTheorem.lean}{62}
\end{theorem}

\ifshowvalidation
The margin check marks link to Lean declarations verifying the adjacent
statements or proof steps. Both main theorems are verified using the
test-chain construction.
\fi

The threshold $\pi(\sB)$ is optimal for every $\sB$.
Indeed, for any $k$-uniform hypergraph $\sC$ on $n\ge k$ vertices with
at least one edge, consider all $n!$ placements of an $n$-vertex
$\sB$-free $k$-uniform hypergraph with $\ex(n,\sB)$ edges on $C$.
Counting edge occurrences over these placements shows that some
intersection with $E_{\sC}$ has relative density at least
$\ex(n,\sB)/\binom{n}{k}\ge\pi(\sB)$, and this intersection is
$\sB$-free (see~\cite[equation~(1.3)]{RRSS} for graphs).
The closure bound in Theorems~\ref{ramsey} and~\ref{main}
is also optimal in general (Section~\ref{sec:sharp}).

A $k$-uniform hypergraph $\sB$ is \emph{$k$-partite} if its vertices
admit a partition into $k$ parts such that every edge meets each part in
one vertex. If $\sB$ is $k$-partite with at least one edge,
$\pi(\sB)=0$ by Erd\H os~\cite{Erd64}; this also follows from
Corollary~\ref{box} and the sharpness argument above.
Taking $\alpha=1/r$ and passing to a largest colour class yields the
corresponding Ramsey statement. For general $\sB$, $1/r$ may not exceed
$\pi(\sB)$, which is why we retain both conclusions in Theorem~\ref{main}.

The distinction between colouring and density is essential.
Reiher, R\"odl and Schacht~\cite[Theorem~1.6]{RRSch} construct,
for every integer $r\ge2$ and every $\varepsilon>0$, a graph of girth six
that is $r$-Ramsey for the six-cycle, although each of its
subgraphs has a six-cycle-free subgraph of relative edge density
at least $5/6-\varepsilon$. Thus the Ramsey property alone does
not ensure the density conclusion, even though the six-cycle has
Tur\'an density zero. For related results see~\cite{RRS,RRSS}.

Although we use partite systems, our proof is not organised as the
usual partite construction, in which picture~0 is made Ramsey by
successive partite amalgamations. We adapt to Ramsey theory ideas
developed in connection with the extension property for partial
automorphisms (EPPA, also known as the Hrushovski property~\cite{Hrushovski,HL}).
In particular, conformal covers~\cite{HO} and group-based acyclic
covers~\cite{Otto,OttoGroupoids} suggest constructions controlling both
the geometry and multiplicities of overlaps of copies; see also~\cite{HKN}.
The latter control is essential for the averaging in the density argument.
Our geometric argument does not require the stronger forest-of-copies
conclusion of Reiher and R\"odl~\cite[Theorem~1.7]{RR}. The proofs are
self-contained apart from the finite Ramsey theorem
(which itself follows from the pigeonhole principle by induction).
Sections~\ref{sec:selection}--\ref{sec:geometry} prove
Theorem~\ref{ramsey}. In Section~\ref{sec:density} we use the same local
modifications to preserve positive sums of weights, and uniform
averaging in the final step gives Theorem~\ref{main}.
The transfer lemma (Lemma~\ref{transfer}) also gives supersaturation
bounds for partite hypergraphs (Section~\ref{sec:super}).

\section{Preliminaries}\label{sec:prelim}

For a set $X$, write $\binom{X}{m}$ for the set of its
$m$-element subsets, and for $f\colon X\to Y$ and $U\subseteq X$
put $f[U]=\{f(x):x\in U\}$.
A vertex of a hypergraph is \emph{isolated} if it belongs to no edge.
Unions of hypergraphs are taken on both vertices and edges.
We write $\sB\subseteq\sX$ for a subhypergraph, meaning $B\subseteq X$
and $E_{\sB}\subseteq E_{\sX}$; it is induced if
$E_{\sB}=E_{\sX}\cap\binom{B}{k}$.
In structural Ramsey theory, copies are usually induced.
To avoid confusion, we use \emph{non-induced copy} of $\sB$ for
a subhypergraph isomorphic to $\sB$, not necessarily induced.

A \emph{homomorphism} $\theta\colon\sB\to\sX$
maps each edge $e$ of $\sB$ to an edge $\theta[e]$ of $\sX$.
By uniformity every such map is injective on each edge.
An embedding is an isomorphism onto an induced subhypergraph.
For $k$-partite hypergraphs with given partitions, a map is
part-preserving if it maps each part into the corresponding part.
Write $\Aut(\sB)$ for the automorphism group of $\sB$.

The small object $\sA$ being coloured in our Ramsey statements is
a single edge with its vertices. We colour its copies, not its
labelled embeddings (see~\cite[Remark~2.2]{HK}).
A strongly induced copy of $\sB$ in $\sC$ is in particular induced.

A \emph{walk} in $\sX$ is defined as a Berge path but allows
repeated vertices and edges, except that consecutive vertices
are distinct. A walk is closed if its first and last vertices
coincide. The incidence graph of $\sX$ is the bipartite graph on
$X\sqcup E_{\sX}$ with adjacency given by membership.
A cycle of length $2j$ in this graph corresponds to a Berge
cycle of length $j$. Thus if $\girth(\sX)>t$, any set of at
most $t$ edges and their vertices gives an incidence forest.\leanverifiedat{\leannew}{ShortGirth/ForestIncidence.lean}{78}

Closure conditions in structural Ramsey theory often describe algebraic
dependencies~\cite{HN}; here we require closure under short paths
between vertices of the subhypergraph.
Note two immediate properties of $s$-closure ($s\ge1$): first,
\emph{transitivity}---if $\sB'\subseteq\sX'$ is $s$-closed in $\sX'$ and
$\sX'\subseteq\sX$ is $s$-closed in $\sX$, then $\sB'$ is $s$-closed in
$\sX$;\leanverifiedat{\leannew}{ShortGirth/PathClosureBasics.lean}{18} second, if $\sB'\subseteq\sX$ is $1$-closed in $\sX$,
$E_{\sB'}\ne\varnothing$, and every isolated vertex of $\sB'$ is also
isolated in $\sX$, then $\sB'$ is strongly induced in $\sX$ (an edge of
$\sX$ meeting $B'$ in at least two vertices lies in $E_{\sB'}$ by
$1$-closure, while a single vertex of intersection is non-isolated in
$\sX$ and hence lies in an edge of $\sB'$).

A family $\F$ of non-induced copies of $\sB$ in $\sX$ is a finite nonempty
set of such subhypergraphs. It \emph{covers} $\sX$ if
$\sX=\bigcup_{\sB'\in\F}\sB'$ and is \emph{$r$-Ramsey} if every
$r$-colouring of $E_{\sX}$ makes a member monochromatic.
Two distinct edges are \emph{compatible} in $\F$ if they occur
together in some member.

Suppose $E_{\sB}\ne\varnothing$ and $\F$ covers $\sX$ with $s$-closed
copies of $\sB$ having distinct edge sets. We may replace the isolated
vertices of each member by one common fresh set of the same size, isolated
in the ambient hypergraph. No path uses a fresh vertex, so the members remain
$s$-closed.\leanverifiedat{\leannew}{ShortGirth/NormalizeClosure.lean}{24}
They become strongly induced by the observation above.\leanverifiedat{\leannew}{ShortGirth/NormalizeClosure.lean}{62}
This preserves the edge sets, the Ramsey property and the weight sums
of Section~\ref{sec:density}. Delete any old vertices left uncovered.
They are isolated, since every edge is still covered.

\begin{definition}[Partite system]\label{def:partite}
An \emph{$\sX$-partite system}
$\clP=(\sP,\loc,(\sX_a)_{a\in\Omega})$ consists of a hypergraph
$\sP$, a homomorphism $\loc\colon\sP\to\sX$ (the \emph{projection}), and subhypergraphs
$\sX_a\subseteq\sP$ (base copies) indexed by a finite nonempty set
$\Omega$ of positions, such that $\sP=\bigcup_{a\in\Omega}\sX_a$
and $\loc|_{X_a}\colon\sX_a\to\sX$ is an isomorphism for each
$a\in\Omega$.
\end{definition}

Compared with the usual notion of an $\sX$-partite system (see~\cite{HK}),
we additionally specify the indexed covering family of base copies.
Base copies are induced by the homomorphism property of $\loc$.
The part of $x\in X$ is $\loc^{-1}(\{x\})$. Write $x_a,e_a$ for
the vertex and edge of $\sX_a$ corresponding to $x,e$ of $\sX$,
and $\sB'_a$ for the lift of $\sB'\subseteq\sX$ to position $a$.
We call $\loc[h]$ the \emph{projection} of an edge $h$ of $\sP$.
For a vertex or edge $t$ of $\sP$ let
$\Omega(t)=\{a\in\Omega:t\text{ belongs to }\sX_a\}$.
For a set $I\subseteq E_{\sX}$, call the edges in $I$ \emph{shared} and the
other edges of $\sX$ \emph{private}; an edge of $\sP$ is shared or private
according to its projection. These are prescribed roles: when gluing
base copies, shared edges may belong to several base copies, whereas
private edges are to belong to just one.

\section{Overview and local modifications}\label{sec:selection}

\subsection{Structure of the proof}\label{sec:overview}

Fix $\sB$, $g\ge2$ with $\girth(\sB)>g$, and $r\ge1$. By Ramsey's
theorem~\cite{Ramsey}, for a sufficiently large complete hypergraph
$\sC_0$ (when $E_{\sB}\ne\varnothing$), the family of all non-induced copies of
$\sB$ in $\sC_0$ is $r$-Ramsey. We remove short cycles while preserving
this property.

\begin{example}[From a triangle to a nine-cycle]\label{ex:triangle}
Take $k=2$, $r=2$, and the two-edge path for $\sB$. The three non-induced
copies of $\sB$ in a triangle $xyz$ form a $2$-Ramsey family. Replace each vertex
by three vertices $x_i,y_j,z_\ell$ and place a triangle on each triple
$x_i,y_j,z_\ell$ ($i,j,\ell\in3$), so every edge belongs to three
triangles. Keep the nine two-edge paths centred at consecutive vertices
of
\[
           x_0y_0z_0\,x_1y_1z_1\,x_2y_2z_2\,x_0 .
\]
These nine paths come from nine distinct triangles and form a $2$-Ramsey
family, since two colours cannot alternate around an odd cycle.\leanverifiedat{\leannew}{ShortGirth/NineCycleExample.lean}{138}

\begin{figure}[!htbp]
\centering
\begin{tikzpicture}[font=\footnotesize,line cap=round,
   plain/.style={draw=black,semithick},picked/.style={draw=black,line width=1.6pt}]
\begin{scope}
 \coordinate (x) at (-.93,-.62);
 \coordinate (y) at (.93,-.62);
 \coordinate (z) at (0,.86);
 \draw[plain] (x)--(z)--(y);
 \draw[picked] (x)--(y);
 \foreach \v/\pos in {x/below,y/below,z/above}
   \node[pt,label=\pos:{$\v$}] at (\v) {};
 \node[leg] at (0,-1.85) {Three paths\\matching of size one};
\end{scope}
\draw[arr] (1.32,.02)--(2.16,.02);
\begin{scope}[xshift=4.01cm]
 \coordinate (x) at (-1.10,-.62);
 \coordinate (y) at (1.10,-.62);
 \foreach \i/\a/\b in {0/-1.10/.53,1/0/.96,2/1.10/.53}{
  \draw[plain] (x)--(\a,\b)--(y);
  \node[pt,label=above:{$z_\i$}] at (\a,\b) {};
 }
 \draw[picked] (x)--(y);
 \node[pt,label=below:{$x_0$}] at (x) {};
 \node[pt,label=below:{$y_0$}] at (y) {};
 \node[leg] at (0,-1.85) {Three triangles\\sharing $x_0y_0$};
\end{scope}
\draw[arr] (5.75,.02)--(6.56,.02);
\begin{scope}[xshift=8.54cm]
 \foreach \i in {0,...,8} \coordinate (n\i) at ({90-40*\i}:1.07);
 \foreach \i/\j in {1/2,3/4,5/6,7/8,8/0} \draw[plain] (n\i)--(n\j);
 \foreach \i/\j in {0/1,2/3,4/5,6/7} \draw[picked] (n\i)--(n\j);
 \foreach \i/\v in {0/x_0,1/y_0,2/z_0,3/x_1,4/y_1,5/z_1,6/x_2,7/y_2,8/z_2}{
  \node[pt] at (n\i) {};
  \node at ({90-40*\i}:1.39) {$\v$};
 }
 \node[leg] at (0,-1.85) {Nine paths\\matching of size four};
\end{scope}
\end{tikzpicture}
\caption{Glue triangles along edges and keep nine paths. The thick
edges on the left and right are maximum matchings.}
\label{fig:triangle}
\end{figure}
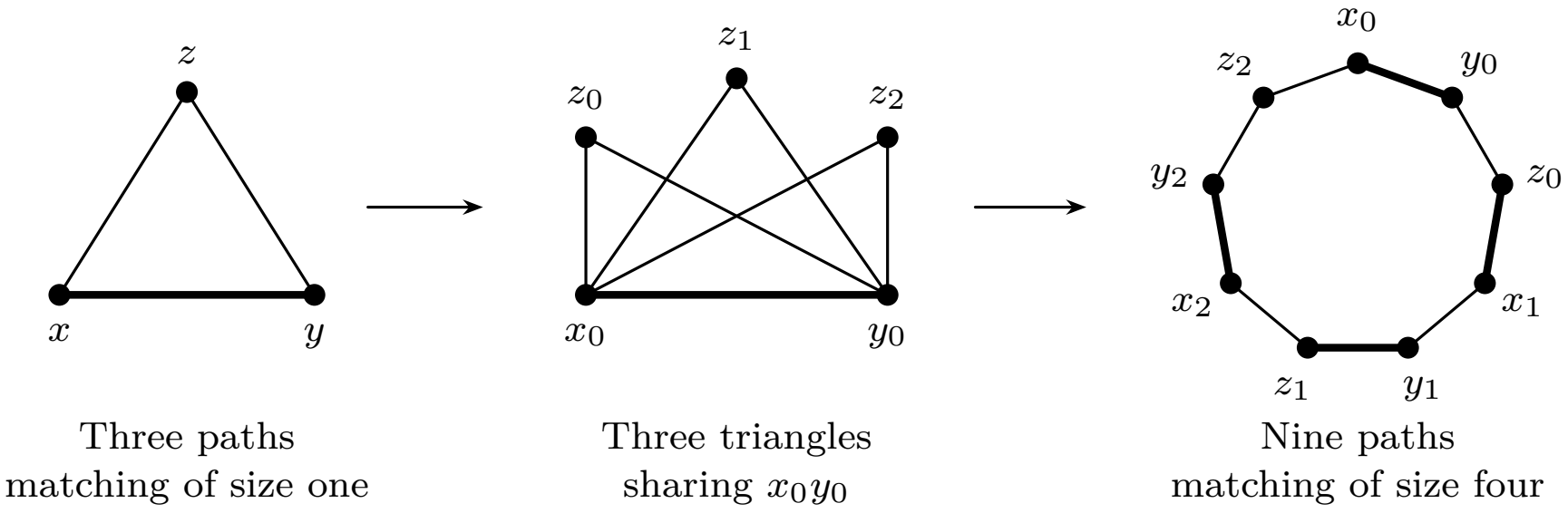

However, a set without a two-edge path is a matching. The largest
matchings have one edge in the triangle and four in the nine-cycle
(Figure~\ref{fig:triangle}). Thus the maximum density rises from $1/3$
to $4/9$, and density $2/5$ no longer forces a path.\leanverifiedat{\leannew}{ShortGirth/NineCycleExample.lean}{145}

\Needspace{5\baselineskip}
By contrast, the Petersen graph (vertices $\binom{5}{2}$, adjacent when
disjoint) is triangle-free and cubic, with ten vertices and fifteen edges.
In every two-colouring, two edges at every vertex agree in colour. A
matching uses at most five edges, so its density is at most $1/3$.\leanverifiedat{\leannew}{ShortGirth/PetersenExample.lean}{135}
\end{example}

\Needspace{6\baselineskip}
\head{How to break a cycle}
Suppose two edges $e,f$ of a cycle are incompatible in the current
family $\F$. Form a partite system keeping $e$ and $f$ private to each
position and sharing edges compatible with $e$. At each position keep
either the members containing $e$ or those omitting $e$, eliminating $f$
or $e$ there. Lemma~\ref{sample} chooses these classes before seeing the
colouring.

\begin{figure}[!htbp]
\centering
\begin{tikzpicture}[font=\footnotesize,
 stage/.style={draw=black,rounded corners=2pt,align=center,
 text width=2.15cm,inner sep=3pt,minimum height=1.05cm}]
\node[stage] (c) at (0,0) {$\sC_0$\\Ramsey theorem};
\node[stage] (r) at (3,0) {$\sR$\\Pairs suffice};
\node[stage] (l) at (6,0) {Linear\\$1$-closed};
\node[stage,fill=figureaccent!25,thick] (g) at (9,0) {Girth $>g$\\$(g-1)$-closed};
\draw[arr] (c)--(r); \draw[arr] (r)--(l); \draw[arr] (l)--(g);
\node[leg,above=1pt] at (1.5,.57) {Initial selection};
\node[leg,above=1pt] at (4.5,.57) {Cartesian round};
\node[leg,above=1pt] at (7.5,.57) {Further rounds};
\node[stage,fill=figureaccent!25,thick,text width=3.1cm] (d) at (9,-1.7) {Edge-uniform family\\Density theorem};
\draw[arr] (g)--(d);
\node[leg,anchor=east] at (7.10,-1.15) {Balancing and\\uniform averaging};
\end{tikzpicture}
\caption{The construction starts with a Ramsey hypergraph. The first
three steps preserve the Ramsey property (or positive weight sums); only the
last step is additional for density.}
\label{fig:roadmap}
\end{figure}
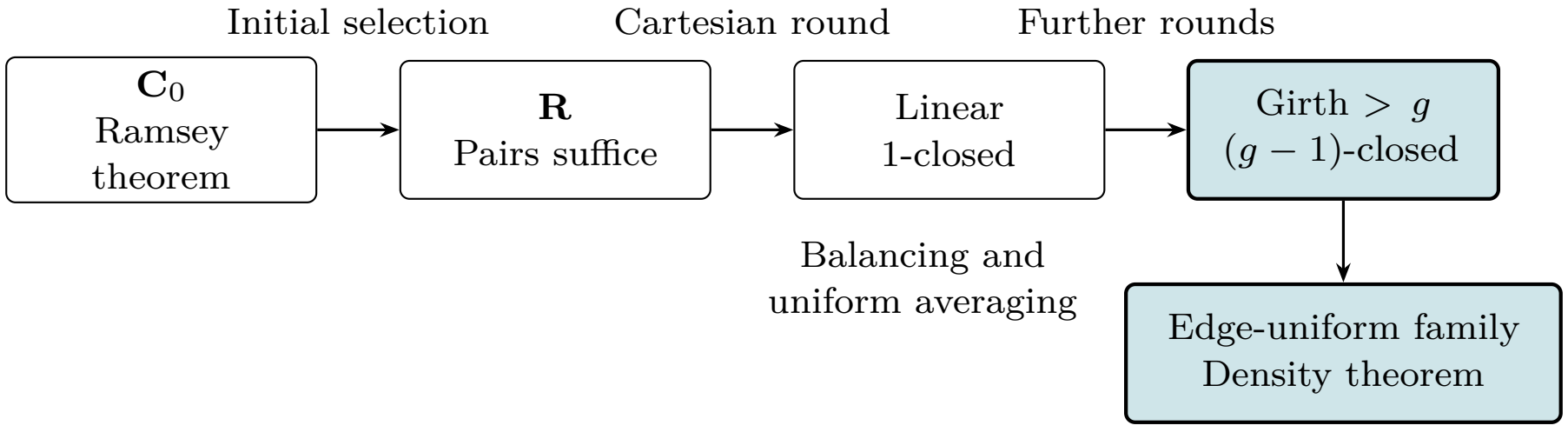

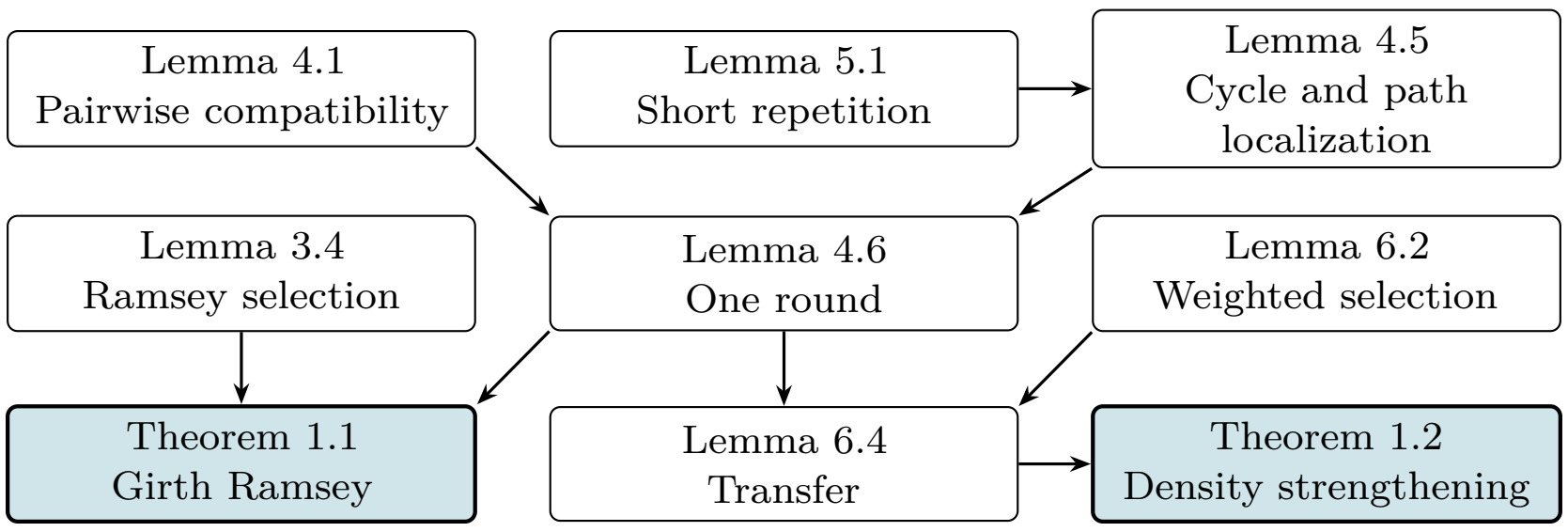
\begin{figure}[!htbp]
\centering
\hypersetup{linkcolor=black}
\begin{tikzpicture}[font=\footnotesize,
 box/.style={draw=black,rounded corners=2pt,align=center,
    text width=3.08cm,inner sep=3pt,minimum height=.80cm},
 endbox/.style={box,fill=figureaccent!25,thick},
 link/.style={arr,rounded corners=3pt}]
\node[box] (pairs) at (-3.82,2.52) {Lemma~\ref{lem:pairs}\\Pairwise compatibility};
\node[box] (rep) at (0,2.52) {Lemma~\ref{repeat}\\Short repetition};
\node[box] (loc) at (3.82,2.52) {Lemma~\ref{local}\\Cycle and path\\localization};
\node[box] (s) at (-3.82,1.22) {Lemma~\ref{sample}\\Ramsey selection};
\node[box] (rnd) at (0,1.22) {Lemma~\ref{round}\\One round};
\node[box] (w) at (3.82,1.22) {Lemma~\ref{weighted}\\Weighted selection};
\node[endbox] (r) at (-3.82,-.12) {Theorem~\ref{ramsey}\\Girth Ramsey};
\node[box] (t) at (0,-.12) {Lemma~\ref{transfer}\\Transfer};
\node[endbox] (d) at (3.82,-.12) {Theorem~\ref{main}\\Density strengthening};
\draw[link] (pairs.south east)--(rnd.north west);
\draw[link] (rep)--(loc);
\draw[link] (loc.south west)--(rnd.north east);
\draw[link] (s)--(r);
\draw[link] (rnd.south west)--(r.north east);
\draw[link] (rnd)--(t);
\draw[link] (w.south west)--(t.north east);
\draw[link] (t)--(d);
\end{tikzpicture}
\caption{Dependencies of the proofs. Both theorems use the same local
modifications; Section~\ref{sec:density} replaces Ramsey selection by
weighted selection and adds uniform averaging.}
\label{fig:dependencies}
\end{figure}

Two difficulties remain. In the triangle every pair of edges lies in a
member, so we first arrange that pairwise compatible edges always lie in
one common member (Lemma~\ref{lem:pairs}). Also, gluing may create short
cycles; Lemma~\ref{local} forces every sufficiently short cycle into one
base copy, where separation applies. Each gluing-and-selection step is
a \emph{local modification} (Figures~\ref{fig:roadmap} and~\ref{fig:dependencies}):
in the separation rounds, each modification deals with a single edge
label, even though the entire hypergraph is replaced. For density
(Section~\ref{sec:density}) we use the same local modifications while
preserving positive sums of signed weights, followed by one uniform averaging
step.

\subsection{Ramsey selection and Cartesian partite systems}

\begin{definition}[Selection problem]\label{def:selection}
A \emph{selection problem} consists of a family $\F$ of non-induced copies of
$\sB$ covering $\sX$, a partition of $\F$ into nonempty classes
$J_0,\ldots,J_{q-1}$, and a set $I$ of shared edges such that
each private edge occurs in at most one class.
For a positive integer $L$, an \emph{$L$-realisation} of this problem
is an $\sX$-partite system
in which private edges lie in exactly one base copy, shared
edges lie in at least $L$ base copies, and distinct positions
share at most one edge.
\end{definition}

A selection $c\colon\Omega\to q$ keeps one class at each position.
Its retained family is
$\F'=\{\sB'_a:a\in\Omega,\ \sB'\in J_{c(a)}\}$, and the retained
hypergraph $\sX'$ is the union of $\F'$.

\begin{example}[Choosing before the private colours are known]
For $r=2$, let $\sX$ be a three-edge star with edges $d,f,h$, and let
$\sB$ be the two-edge path. Share $f,h$ and partition the three paths
according to whether they contain the private edge $d$. If $f,h$
have the same colour, retain the path omitting $d$; otherwise retain
both paths containing $d$. Either choice gives a monochromatic path
regardless of the colour of $d$. The point of the next lemma is that
one can choose the classes in advance, without knowing any colours.
\end{example}

\begin{lemma}[Ramsey selection]\label{sample}
For a selection problem with an $r$-Ramsey family $\F$,
every $L$-realisation admits a selection retaining an $r$-Ramsey
family, provided $L$ is sufficiently large in terms of $r,q,|I|$.\leanverifiedat{\leannew}{ShortGirth/RamseyRealizationSelection.lean}{63}
\end{lemma}

The greedy argument below is in the spirit of the selectivity
construction of Erd\H os, Ne\v set\v ril and R\"odl~\cite[proof of
Lemma~2.4]{ENR}.

\begin{proof}
For $q=1$ take $L=1$. Assume $q\ge2$ and choose $L\ge1$ so that
$r^{|I|/L}(q-1)<q$. Let $E_{\mathrm{sh}}=\{h\in E_{\sP}:\loc[h]\in I\}$
and fix $\phi\colon E_{\mathrm{sh}}\to r$. At $a\in\Omega$, call
$j\in q$ \emph{good} if every extension of
$\phi|_{E_{\mathrm{sh}}\cap E_{\sX_a}}$ to $E_{\sX_a}$ makes some
$\sB'_a$ ($\sB'\in J_j$) monochromatic. At least one $j\in q$ is good at
$a$: otherwise colourings of the private edges of each class avoiding
monochromatic members fit together (as no private edge occurs in two
classes) and contradict the fact that $\F_a\cong\F$ is $r$-Ramsey.

Double counting incidences with positions gives
$L|E_{\mathrm{sh}}|\le n|I|$, where $n=|\Omega|$.\leanverifiedat{\leannew}{ShortGirth/IncidenceCounting.lean}{37}
Visit the positions in turn. At each position choose a class good for
as many of the remaining shared-edge colourings as possible, and discard
those colourings. At least a fraction $1/q$ disappears at every step.
After $n$ steps at most
\[
        r^{n|I|/L}(1-1/q)^n<1
\]
colourings remain. Thus every shared-edge colouring has a position
where the selected class is good. Extend any colouring of $E_{\sX'}$
to $E_{\sP}$; at such a position a retained member is monochromatic.
\end{proof}

\begin{definition}[Cartesian $\sX$-partite system]\label{def:cartesian}
Given positive integers $\ell_f$ for $f\in E_{\sX}$, take one copy
$\sX_a$ of $\sX$ at each position $a\in\Omega=\prod_{f\in E_{\sX}}\ell_f$.
The \emph{Cartesian $\sX$-partite system} with multiplicities $\ell_f$
is obtained by making the following identifications for each $x\in X$:
\begin{equation}\label{eq:cube}
 x_a=x_b\quad\Longleftrightarrow\quad
 a_f=b_f\quad\text{for every }f\in E_{\sX}\text{ with }x\notin f .
\end{equation}
The projection sends $x_a$ to $x$.
\end{definition}

By~\eqref{eq:cube}, $e_a=e_b$ precisely when $a$ and $b$ agree
outside coordinate $e$, since no other $k$-edge contains $e$.
Thus $\Omega(e_a)$ is the coordinate line of length
$\ell_e$ through $a$ in direction $e$. Two distinct positions share
at most one edge. Taking $\ell_f=L$ on shared edges and $\ell_f=1$
on private edges therefore gives an $L$-realisation. In
Example~\ref{ex:triangle} all three multiplicities are~$3$.

We shall use the following observation twice. Each set $\Omega(x_a)$
or $\Omega(e_a)$ is specified by fixing some coordinates. If such sets
intersect pairwise, they have a common position, since no coordinate
is prescribed two different values.

\section{From pairs of edges to short cycles}\label{sec:rounds}

Fix $\sB$ with $\girth(\sB)>g\ge2$ and $|E_{\sB}|\ge2$. The structural
results below hold for \emph{every} choice of one class per position.

\subsection{Making pairs suffice}

Let a family $\F_0$ of non-induced copies of $\sB$ cover $\sC_0$.
Share all edges, take the Cartesian $\sC_0$-partite system with
$\ell_f=L$ for every $f\in E_{\sC_0}$, and partition $\F_0$ into singleton classes.
Write $\RR$ for the family retained by a selection and $\sR$
for its union.

\begin{lemma}[Pairwise compatibility in $\sR$]\label{lem:pairs}
For every such selection:
\begin{enumerate}
\item distinct positions give distinct members of $\RR$,
any two sharing at most one edge;
\item every nonempty set of pairwise compatible edges of $\sR$
lies in one member of $\RR$.\leanverifiedat{\leannew}{ShortGirth/CartesianReference.lean}{21}
\end{enumerate}
\end{lemma}

\begin{figure}[!htbp]
\centering
\begin{tikzpicture}[font=\footnotesize,line cap=round]
\coordinate (x) at (-1.12,-.60);
\coordinate (y) at (1.12,-.60);
\coordinate (z) at (0,.94);
\draw[black,thick] (x)--node[below]{$e$}(y)--node[right]{$f$}(z)--node[left]{$h$}(x);
\foreach \p in {x,y,z} \node[pt] at (\p) {};
\node[left=2pt] at (x) {$\{e,h\}$};
\node[right=2pt] at (y) {$\{e,f\}$};
\node[above=2pt] at (z) {$\{f,h\}$};
\node[leg] at (0,-1.34) {Three different witnesses};
\draw[arr] (2.40,.07)--(3.43,.07);
\begin{scope}[xshift=6.18cm,yshift=.12cm]
\foreach \x/\y/\s/\pos in {1.76/0/e/right,1.04/.92/f/above,-1.04/.92/h/above}{
 \draw[black,thick] (-\x,-\y)--(\x,\y) node[\pos]{$\s$};
 \foreach \t in {-1,1} \fill[black] (\t*\x,\t*\y) circle(1.7pt);
}
\node[pt,inner sep=2.15pt] at (0,0) {};
\node[below=2pt] at (0,0) {$a^*$};
\node[leg] at (0,-1.46) {A unique common position};
\end{scope}
\end{tikzpicture}
\caption{In the triangle, three different paths witness compatibility.
After the Cartesian step all three pairs would have to be witnessed
at $a^*$. A single two-edge path cannot contain them all.}
\label{fig:lines}
\end{figure}
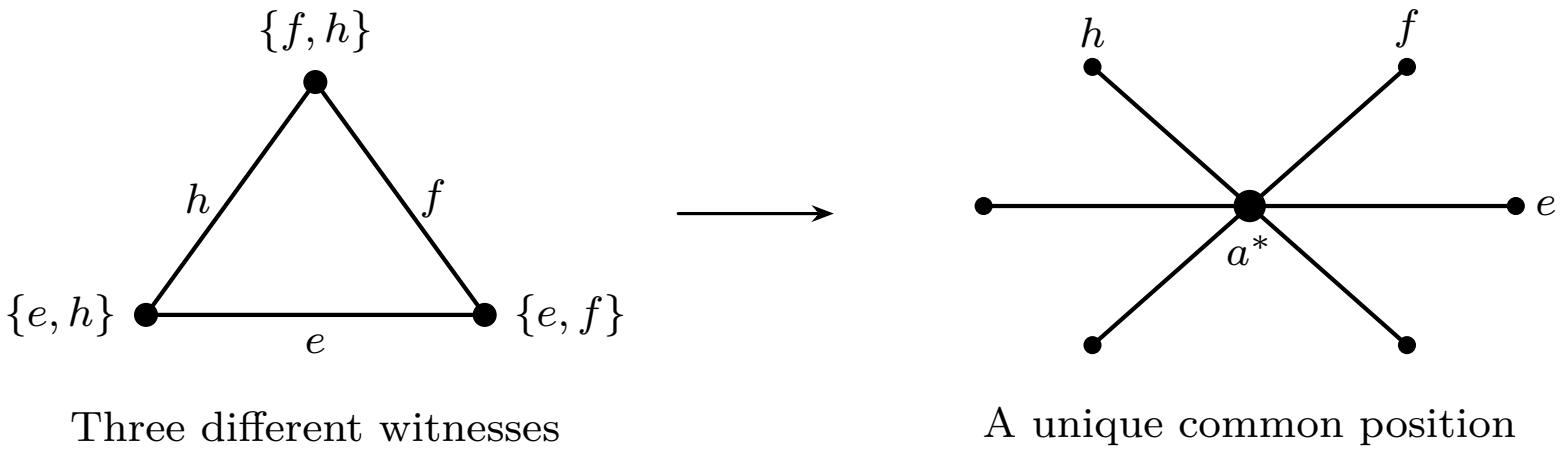

\begin{proof}
Two distinct positions share at most one edge. As each member
has at least two edges, (1) follows.

For (2), a single edge already belongs to a member.
For two or more pairwise compatible edges, their position lines
intersect pairwise, hence have a common position $a^*$. Any two of
the edges occur together only at $a^*$. Thus the one member retained
there must contain every pair (Figure~\ref{fig:lines}).
\end{proof}

Conditions~(1) and~(2) say that the auxiliary hypergraph with vertex set
$E_{\sR}$ and hyperedges $E_{\sB'}$ for $\sB'\in\RR$ is linear and
\emph{conformal}, respectively. The latter property is central in the
cover construction of Hodkinson and Otto~\cite[Theorem~7]{HO}.
Here we obtain both properties by selection in a Cartesian system.

\subsection{Separating incompatible pairs}

Fix $(\sR,\RR)$ as in Lemma~\ref{lem:pairs}. Let $\F$ cover $\sX$ and
let $\rho\colon\sX\to\sR$ be a homomorphism mapping each member of
$\F$ isomorphically to a member of $\RR$. The \emph{label} of an
edge $h$ of $\sX$ is $\rho[h]$. The hypergraph $\sR$ of labels stays
fixed while $\sX$ changes.

\begin{definition}[Round]\label{def:round}
A \emph{round} on $(\sX,\F,\rho)$ consists of one step for each
$e\in E_{\sR}$, in any order. In the step for $e$, mark all edges of
the current $\sX$ with label $e$. If there are none, skip this step.
Otherwise proceed as follows.
\begin{enumerate}
\item For each mark $h$, form the class $J_h$ of members of $\F$
containing $h$. The members containing no mark form one further
class, if nonempty.
\item Share precisely the edges whose labels are compatible with
$e$ in $\RR$.
\item Choose an $L$-realisation with projection $\loc$ and select one class
at each position. Replace
$(\sX,\F,\rho)$ by $(\sX',\F',\rho\circ\loc|_{X'})$, where
$\F'$ is the retained family and $\sX'$ its union.
\end{enumerate}
The parameter $L$ may vary. A round using only Cartesian realisations
is \emph{Cartesian}.
\end{definition}

Since $\rho$ is an isomorphism on each member, a member containing
a mark has all its other edges shared. Thus the classes partition
$\F$ and each private edge occurs in only one class.\leanverifiedat{\leannew}{ShortGirth/MarkPartition.lean}{83}

A surviving mark $h_a$ belongs only to the base copy at $a$, so
$J_h$ was chosen there. Every other private edge at $a$ disappears,
since no member of $J_h$ contains it. Thus:
\begin{quote}
\emph{In a base copy containing a surviving mark with label $e$, every
other surviving edge has a label distinct from and compatible with $e$
in $\RR$.}\leanverifiedat{\leannew}{ShortGirth/MarkedStep.lean}{60}
\end{quote}

For example, consider two $3$-edges $\{u,v,z\}$ and $\{u,v,w\}$
with incompatible labels. In a Cartesian step marking the first edge,
no shared edge can contain both $u$ and $v$, by linearity of the
members of $\RR$. Thus $u_a,v_a$ together determine $a$
by~\eqref{eq:cube}. If the first edge survives there, the second
cannot survive on the same pair.

\begin{lemma}[Tracing edges through a round]\label{lem:trace}
In every round:
\begin{enumerate}
\item If distinct members share at most one edge, this remains true.\leanverifiedat{\leannew}{ShortGirth/LiftedSparseFamily.lean}{15}
Members retained at different positions in a step are distinct.\leanverifiedat{\leannew}{ShortGirth/LiftedSparseFamily.lean}{58}
\item Project a nonempty set $S$ of final edges back through the
round. If at each step the edges lie in a single base copy, then
their labels are distinct and lie in one member of $\RR$.\leanverifiedat{\leannew}{ShortGirth/CartesianReferenceConformal.lean}{86}
\end{enumerate}
\end{lemma}

\begin{proof}
For (1), at the same position the intersection property is
inherited, and distinct positions share at most one edge.
For (2), the isomorphism on each base copy keeps the edges
distinct. The label of an edge in $S$ was not skipped, since labels are
preserved. For each pair, apply the rule above at the step processing
the label of the first edge. Their labels are distinct
and compatible, so Lemma~\ref{lem:pairs}(2) puts them together.
\end{proof}

\subsection{Keeping a cycle together}

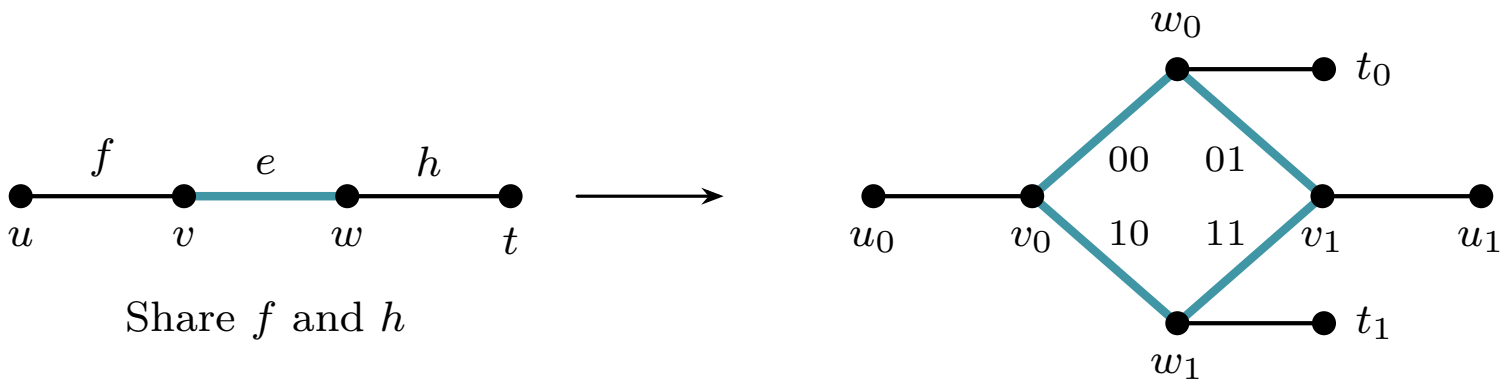
\begin{figure}[!htbp]
\centering
\begin{tikzpicture}[font=\footnotesize,line cap=round]
\begin{scope}
 \draw[black,thick] (0,0)--node[above]{$f$}(1.08,0)
 (2.16,0)--node[above]{$h$}(3.24,0);
 \draw[figureaccent,line width=1.6pt] (1.08,0)--node[above,text=black]{$e$}(2.16,0);
 \foreach \i/\v in {0/u,1/v,2/w,3/t}
  \node[pt,label=below:{$\v$}] at (1.08*\i,0) {};
 \node[leg] at (1.62,-.82) {Share $f$ and $h$};
\end{scope}
\draw[arr] (3.68,0)--(4.65,0);
\begin{scope}[xshift=7.65cm]
 \coordinate (v0) at (-.96,0); \coordinate (v1) at (.96,0);
 \coordinate (w0) at (0,.84); \coordinate (w1) at (0,-.84);
 \draw[black,thick] (-2.01,0)--(v0) (v1)--(2.01,0)
 (w0)--(.97,.84) (w1)--(.97,-.84);
 \draw[figureaccent,line width=1.6pt] (v0)--(w0)--(v1)--(w1)--(v0);
 \foreach \x/\y/\a/\b in {-.32/.245/0/0,.32/.245/0/1,-.32/-.245/1/0,.32/-.245/1/1}
    \node[font=\scriptsize,text=black,inner sep=.2pt] at (\x,\y) {$\a\b$};
 \node[pt,label=below:{$v_0$}] at (v0) {};
 \node[pt,label=below:{$v_1$}] at (v1) {};
 \node[pt,label=above:{$w_0$}] at (w0) {};
 \node[pt,label=below:{$w_1$}] at (w1) {};
 \node[pt,label=below:{$u_0$}] at (-2.01,0) {};
 \node[pt,label=below:{$u_1$}] at (2.01,0) {};
 \node[pt,label=right:{$t_0$}] at (.97,.84) {};
 \node[pt,label=right:{$t_1$}] at (.97,-.84) {};
\end{scope}
\end{tikzpicture}
\caption{At position $a_f a_h\in 2^2$ the middle edge is
$v_{a_h}w_{a_f}$. Its four copies form a four-cycle across four positions.}
\label{fig:cartesian}
\end{figure}

\begin{example}[A four-cycle in a Cartesian partite system]\label{ex:square}
Take the path $\sX=(u,f,v,e,w,h,t)$ with $k=2$ and multiplicities
$\ell_f=\ell_h=2$, $\ell_e=1$. Omitting the constant coordinate,
we get $e_{(a_f,a_h)}=\{v_{a_h},w_{a_f}\}$ by~\eqref{eq:cube}.
These four edges form a cycle (Figure~\ref{fig:cartesian}).
\end{example}

\Needspace{8\baselineskip}
\begin{lemma}[Cycle and path localization]\label{local}
Let $s\ge1$ be an integer, and let $\sX$ be a hypergraph
with $\girth(\sX)\ge s+2$. For any positive integers $\ell_f$
($f\in E_{\sX}$), there exists an $\sX$-partite system
$\clP=(\sP,\loc,(\sX_a)_{a\in\Omega})$ such that:
\begin{enumerate}
\item $|\Omega(f_a)|=\ell_f$ for every $f\in E_{\sX}$ and $a\in\Omega$,
and $|\Omega(h)\cap\Omega(h')|\le1$ for all distinct $h,h'\in E_{\sP}$;
\item every cycle of length at most $2s+1$ in $\sP$ lies in a single
base copy $\sX_a$, and every base copy $\sX_a$ is $s$-closed in $\sP$.\leanverifiedat{\leannew}{ShortGirth/LocalizationWitness.lean}{112}
\end{enumerate}
\end{lemma}

\Needspace{6\baselineskip}
\begin{lemma}[One round]\label{round}
Suppose $\girth(\sB)>g\ge2$ and $|E_{\sB}|\ge2$.
\begin{enumerate}
\item A Cartesian round gives a linear hypergraph and a family of
$1$-closed copies.\leanverifiedat{\leannew}{ShortGirth/OneClosed.lean}{64}
\item For $1\le s\le g-1$, starting with girth at least $s+2$,
a round using Lemma~\ref{local} produces girth at least
$\min(g+1,2s+2)$ and $s$-closed members.\leanverifiedat{\leannew}{ShortGirth/QuotientClosure.lean}{96}
\end{enumerate}
\end{lemma}

\begin{proof}
\emph{Linearity and $1$-closure.}
We maintain that any member meeting an edge of a processed label
in at least two vertices contains that edge. Such an edge is also
unique through the pair: every other edge on the pair belongs to
some member, which would then contain both, contrary to linearity
of $\sB$. A skipped label is absent and does not affect the invariant.

At the step for label $e$, consider a surviving edge $f_a$ whose
label is $e$ or was processed earlier, and a retained member $\sB'_b$ meeting it in a pair $x_a=x_b,y_a=y_b$.
By~\eqref{eq:cube} the positions $a,b$ can differ only on
coordinates indexed by edges containing both $x$ and $y$.
If $\rho[f]=e$, no shared edge of $\sX$ contains that pair, for its label
would be compatible with $e$ and meet it in two vertices. Thus
$a=b$, and all members retained at $a$ contain the mark $f_a$.
If the label of $f$ was processed earlier, induction gives
$f\in E_{\sB'}$ and uniqueness through $x,y$. Only coordinate
$f$ can differ, fixing the edge $f_a=f_b$. At the end every label
has been processed, giving linearity and $1$-closure.

\head{Cycles}
The bound $\girth(\sX)\ge s+2$ persists at every step,
since a shorter cycle lies in a single base copy and projects
isomorphically to the preceding hypergraph.\leanverifiedat{\leannew}{ShortGirth/RetainedGirth.lean}{63} Now follow a cycle of
length at most $\min(g,2s+1)$ backwards through the round.
Lemma~\ref{lem:trace}(2) gives a closed walk of distinct edges in
a member of $\RR$. Consecutive vertices remain distinct, so the walk has
length at least $\girth(\sB)$ (take a shortest segment between repeated
vertices), a contradiction.\leanverifiedat{\leannew}{ShortGirth/ClosedBergeWalk.lean}{42}

\head{Paths}
Follow a retained member and a path $P$ of length at most $s$
between its vertices backwards through the round. At each step
the base copy where that member was retained contains $P$ by
$s$-closure. By Lemma~\ref{lem:trace}(2) the member and the path
together have at most $|E_{\sB}|$ edges. Thus the member contains
every edge of the path.\leanverifiedat{\leannew}{ShortGirth/QuotientClosure.lean}{51}
\end{proof}

\begin{proof}[Proof of Theorem~\ref{ramsey} assuming Lemma~\ref{local}]
If $|E_{\sB}|\le1$, take $\sC=\sB$. Otherwise, by Ramsey's
theorem~\cite{Ramsey} choose a complete hypergraph $\sC_0$ whose family
$\F_0$ of all non-induced copies of $\sB$ is $r$-Ramsey.
Use Lemma~\ref{sample} to select singleton classes in the Cartesian
system of Lemma~\ref{lem:pairs}, obtaining an $r$-Ramsey family
$\RR$ on $\sR$. Run one Cartesian round (Lemma~\ref{round}(1))
from $(\sR,\RR,\mathrm{id}_R)$, keeping the family $r$-Ramsey via
Lemma~\ref{sample}. If $g\ge3$, apply Lemma~\ref{round}(2) (with
Lemma~\ref{sample}) starting at $s=1$
and updating $s\leftarrow\min(2s,g-1)$ after each round until completing
$s=g-1$.\leanverifiedat{\leannew}{ShortGirth/QuotientRoundIteration.lean}{17} Distinct members share at most one edge by
Lemma~\ref{lem:trace}(1), so their edge sets are distinct. The replacement
of isolated vertices from Section~\ref{sec:prelim} makes them strongly
induced, preserving closure and the Ramsey property.
\end{proof}

\begin{remark}[When Cartesian systems suffice]\label{rem:cartesian}
Let $\sX$ be linear. If a Cartesian base copy $\sX_a$ contains two
vertices of $f_b$, then $a,b$ agree outside coordinate $f$
by~\eqref{eq:cube} and linearity. Thus $f_b=f_a$, so every base copy
is $1$-closed and $\sP$ is linear.
For a $3$-cycle, the position sets of its three vertices intersect
pairwise. They have a common position $c$, so $1$-closure puts the
cycle in $\sX_c$. The same argument applies to a two-edge path
whose endpoints lie in some $\sX_a$. If $\girth(\sX)\ge4$, the
projected endpoints cannot lie in a common edge, since the path
projects isomorphically to $\sX$. Hence~\eqref{eq:cube} forces
$c=a$, giving $2$-closure. Since Lemma~\ref{round}(2) uses only
cycles of length at most $\min(g,2s+1)$ and $s$-closure, Cartesian
systems suffice for $s=1$ and for $(g,s)=(3,2)$---hence throughout the
entire paper whenever $g\le3$.
\end{remark}

\section{Keeping short cycles in one base copy}\label{sec:geometry}

In Figure~\ref{fig:cartesian}, changing $f$ and then $h$ reaches
the same position as changing $h$ and then $f$. We will distinguish
these two orders for disjoint edges. Changes on meeting edges
must still commute.
The use of permutations and controlled overlaps is related to Otto's
constructions of highly acyclic groups and hypergraph covers~\cite{Otto,OttoGroupoids}.
Our localization condition is different: we prescribe edge multiplicities
and control paths and cycles in the underlying $k$-uniform hypergraph.

\subsection{Recording changes by cycles}
Put $I=\{f\in E_{\sX}:\ell_f>1\}$. We construct finite permutations
$T_f$ of order $\ell_f$, with $T_f,T_h$ commuting whenever $f$ and $h$
meet. The subgroup generated by these permutations is a finite quotient
of the graph product of the cyclic groups of orders $\ell_f$, with
commutation prescribed by the intersection graph of the edges in $I$
(see~\cite{Green,HW}). We construct the finite quotient explicitly
rather than appeal to residual finiteness of graph products.
Think of $T_f$ as moving a token around a cycle of $\ell_f$ points.
To record the order of changes on disjoint edges, join their cycles
in a chain. When $\ell_f=2$, the cycle is a transposition.

\begin{figure}[htbp]
\centering
\begin{tikzpicture}[font=\footnotesize,>=Stealth,scale=.94,
 pt2/.style={circle,draw=black,fill=white,inner sep=2pt},
 circ/.style={semithick,shorten >=4pt,shorten <=4pt,-{Stealth[length=4.5pt]}}]
\coordinate (a) at (0,0); \coordinate (b) at (2.65,0);
\coordinate (c) at (5.3,0); \coordinate (d) at (7.95,0);
\coordinate (u) at (1.325,.97); \coordinate (w) at (6.625,.97);
\draw[circ,black] (a)--(u); \draw[circ,black] (u)--(b); \draw[circ,black] (b)--(a);
\draw[circ,black] (b) to[bend left=27] (c);
\draw[circ,black] (c) to[bend left=27] (b);
\draw[circ,black] (c)--(d); \draw[circ,black] (d)--(w); \draw[circ,black] (w)--(c);
\foreach \p/\i in {a/0,b/1,c/2,d/3} \node[pt2,label=below:{$v_{\i}$}] at (\p) {};
\node[pt2] at (u) {}; \node[pt2] at (w) {};
\node[above,text=black] at (1.325,1.22) {$f_1,\ d_1=2$};
\node[above,text=black] at (3.975,.55) {$f_2,\ d_2=1$};
\node[above,text=black] at (6.625,1.22) {$f_3,\ d_3=1$};
\draw[figureaccent,line width=1.4pt,-{Stealth[length=4pt]}] (0,-.7)--(7.95,-.7);
\node[below,text=black] at (3.975,-.7) {The selected changes move the token from $v_0$ to $v_3$.};
\end{tikzpicture}
\caption{A test for three changes, with multiplicities $3,2,3$.
Consecutive labels are disjoint; the first and third may coincide.
Arrows on each cycle specify its permutation.}
\label{fig:tokens}
\end{figure}
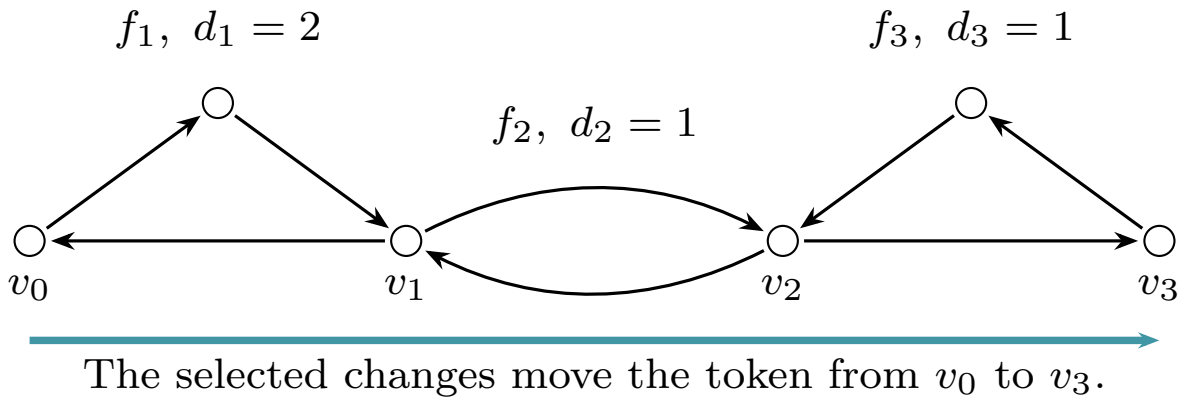

Put $M=(2s+1)|E_{\sX}|$. For every list of $1\le t\le M$ pairs
$(f_i,d_i)$ with $f_i\in I$, $0<d_i<\ell_{f_i}$ and consecutive $f_i$
disjoint, construct a separate test as follows. Take $t$ sets of
$\ell_{f_i}$ points in a chain: the $i$-th set contains the two
junctions $v_{i-1},v_i$ and $\ell_{f_i}-2$ new points, all distinct.
On that set let $T_{f_i}$ act by a cyclic permutation chosen so that
$T_{f_i}^{d_i}(v_{i-1})=v_i$ (Figure~\ref{fig:tokens}). This is possible
even when $d_i$ and $\ell_{f_i}$ are not coprime: place the junctions
$d_i$ steps apart in the cyclic ordering.
Let $T_f$ act on all sets labelled $f$ in all tests in this way,
fixing every other point. These sets are disjoint, and the supports
of $T_f,T_h$ are disjoint whenever distinct $f,h$ meet.
The one-set tests ensure that $T_f$ has order $\ell_f$; for $f\notin I$
let $T_f$ be the identity. If $I=\varnothing$, there are no tests or
changes.\leanverifiedat{\leannew}{ShortGirth/TestUniverse.lean}{59}

\head{Positions}
Take all permutations of the finite test set as positions. A step at $x$
takes a position $\sigma$ to
\[
                  \Bigl(\prod_{f\in I,\,x\in f}
                             T_f^{d_f}\Bigr)\sigma,
                  \qquad d_f\in\ell_f .
\]
Identify $x_\sigma$ with $x_\tau$ exactly when such a step takes
$\sigma$ to $\tau$. The factors commute and have the prescribed orders,
so this is an equivalence relation. Equivalently, $x_\sigma$ corresponds
to the right coset containing $\sigma$ of the subgroup generated by the
$T_f$ with $x\in f$, as in group-based hypergraph constructions~\cite{Otto}.
Put $e_\sigma=\{x_\sigma:x\in e\}$ and project $x_\sigma$ to $x$.

The one-set tests recover every exponent in a step from its multiplier:
on the test labelled $f$, only $T_f$ acts.\leanverifiedat{\leannew}{ShortGirth/TestDetection.lean}{163} If $\tau$ contains
$e_\sigma$, then $\tau\sigma^{-1}$ is a step at every vertex of $e$,
so its nonzero exponents can only belong to edges containing $e$.
By uniformity the positions of $e_\sigma$ are precisely
$T_e^d\sigma$ for $d\in\ell_e$.\leanverifiedat{\leannew}{ShortGirth/UniformEdgePositions.lean}{49} Two distinct edges cannot share two
positions: if their projections differ, the one-set tests distinguish
nontrivial powers of the respective permutations, and if their
projections agree they cannot belong to even one common base copy.\leanverifiedat{\leannew}{ShortGirth/PartiteProperties.lean}{80}
This proves Lemma~\ref{local}(1).

\subsection{Following one token}
A step \emph{changes} $f$ when $d_f\ne0$. In at most $2s+1$ steps
there are at most $M$ changes. Call a sequence \emph{reduced} if
between any two changes of the same edge $f$ there is a change on
an edge disjoint from $f$. Changes within a step commute and may be
read in any order.

Given a reduced sequence with at least one change, select its first change,
then always the next change on an edge disjoint from the last selected
edge, until no further selection is possible.

Use the test for the selected pairs $(f_i,d_i)$. A token at $v_0$
advances to the next junction at each selected change. At $v_i$ it
can move only under $T_{f_i}$ or $T_{f_{i+1}}$, if there is another set.
The former cannot change again before the next selection, by reducedness;
the latter does not change until selected, by the selection rule. After
the last selection, all remaining changes meet $f_t$, so reducedness
prevents $f_t$ from changing again and the token stays at $v_t$. Thus a
reduced sequence of at most $2s+1$ steps with at least one change
moves a token.\leanverifiedat{\leannew}{ShortGirth/ReducedWord.lean}{36}

A sequence of steps is \emph{closed} if it returns to its starting
position, that is, if the product of its multipliers is the identity.

\begin{lemma}[Short repetition]\label{repeat}
In a closed sequence of $2\le m\le2s+1$ steps with at least one
change, some edge $f$ changes in steps $i$ and $i+j$ (indices modulo
$m$), where $1\le j\le s$, and every change in the intervening
steps meets $f$.\leanverifiedat{\leannew}{ShortGirth/StepBoundary.lean}{275}
\end{lemma}
\begin{proof}
The whole sequence cannot be reduced, since it restores every token.
Take two changes of $f$ with every intervening change meeting $f$.
If their interval has at most $s+1$ steps, we are done. Otherwise
the complementary interval, including both end steps, has at most
$(2s+1)-(s+2)+2=s+1$ steps.

If this shorter interval is not reduced, it contains the required
pair of changes. Otherwise read it starting with the
change of $f$ in its first step. The selection must include a second
edge $f_2$ disjoint from $f$, since $f$ changes again. The token
therefore reaches $v_t$ with $t\ge2$. In the remaining steps only
edges meeting $f$ change. Without $T_{f_2}$ the token cannot cross
the second set back to $v_1$, contradicting its return to $v_0$.
\end{proof}

\subsection{Following a cycle}
A short repetition confines the intervening segment of the projected
cycle to an incidence forest, where it must turn back. At the first
turn, we find a change disjoint from the repeated edge.

\begin{figure}[htbp]
\centering
\begin{tikzpicture}[font=\footnotesize,>=Stealth,
 ed/.style={draw=black,rounded corners=2pt,fill=white,minimum width=.6cm,minimum height=.48cm},
 ve/.style={circle,fill=black,inner sep=1.7pt}]
\node[ed,thick,fill=figureaccent!25] (f) at (0,0) {$f$};
\node[ve,label=below:$y_0$] (y0) at (1.05,0) {};
\node[ed] (e1) at (2.05,0) {$e_1$};
\node[ve,label=below:$y_1$] (y1) at (3.05,0) {};
\node at (3.6,0) {$\cdots$};
\node[ed] (ei) at (4.65,0) {$e_i$};
\node[ve,label=below:$y_i$] (yi) at (5.75,0) {};
\node[ed,thick,fill=figureaccent!25] (p) at (6.85,0) {$p$};
\draw[black,semithick] (f)--(y0)--(e1)--(y1)--(3.35,0)
 (3.85,0)--(ei)--(yi)--(p);
\draw[->,black,semithick] (yi) to[bend right=45] node[above] {$e_{i+1}=e_i$} (ei);
\node[ve,draw=black,fill=white] (u) at (3.425,1.56) {};
\draw[figureaccent,dashed,thick] (f.north) to[out=60,in=180] (u)
 (u) to[out=0,in=120] (p.north);
\node[above=1.5pt,text=black] at (u) {A common vertex would create a cycle};
\end{tikzpicture}
\caption{First reversal in the incidence walk. The change of $p$
extends a simple path away from $f$, so the two edges are disjoint.}
\label{fig:reversal}
\end{figure}
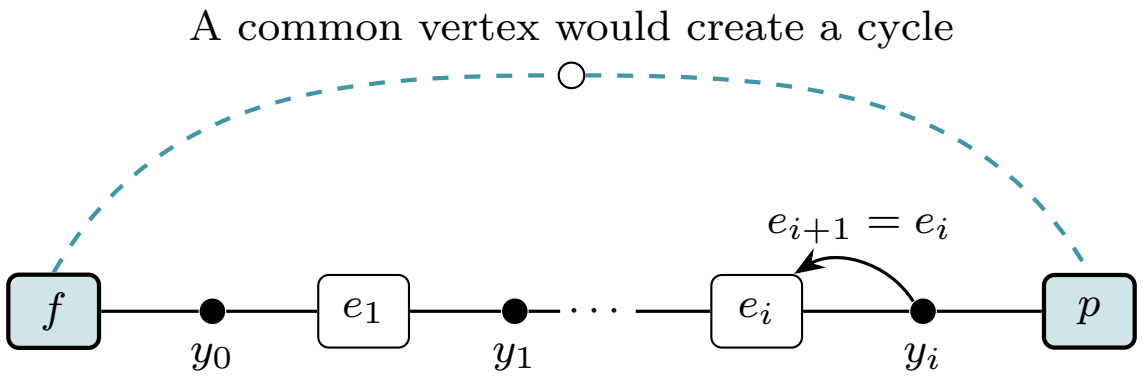

\begin{proof}[Completion of the proof of Lemma~\ref{local}]
Let $x_0,h_1,x_1,\ldots,h_m,x_m=x_0$ be a cycle in $\sP$ of
length at most $2s+1$, with projected vertices $y_i$ and edge
projections $e_i$. Choose a position $\xi_i$ of each $h_i$. We have
a step from $\xi_{i-1}$ to $\xi_i$ at $y_{i-1}$, with indices
read cyclically.\leanverifiedat{\leannew}{ShortGirth/RawPositionStep.lean}{24}

\head{Choosing the positions}
Replacing $\xi_i$ by $T_{e_i}^d\xi_i$ leaves $h_i$ unchanged.\leanverifiedat{\leannew}{ShortGirth/AdjustmentGeometry.lean}{31}
It adds $d$ to the exponent of $e_i$ in step $i$ and subtracts $d$
in step $i+1$, modulo $\ell_{e_i}$, leaving all other exponents
unchanged. If the projections are not all equal, start at a change
of projection, so $e_m\ne e_1$. For $i=1,\ldots,m$ in turn, cancel
the exponent of $e_i$ in step $i$. The last adjustment does not undo
the first, since it affects only $e_m$ in step~$1$.\leanverifiedat{\leannew}{ShortGirth/NormalizedTaggedGap.lean}{37}
If all projections coincide, cancel the exponent of the common
edge in steps $2,\ldots,m$. Only step~$1$ can then change this edge, so it cannot
be the repeated edge of Lemma~\ref{repeat}.\leanverifiedat{\leannew}{ShortGirth/NormalizedTaggedGap.lean}{68}

\Needspace{6\baselineskip}
\head{The first reversal}
If any change remains, renumber using Lemma~\ref{repeat} so that
steps $1$ and $j+1$ change $f$, where $1\le j\le s$, and all
intervening changes meet $f$. Then $y_0,y_j\in f$ and $e_1\ne f$.
In the incidence forest of these at most $j+1$ edges of $\sX$, the walk
\[
                  f,y_0,e_1,y_1,\ldots,e_j,y_j
\]
must reverse somewhere. Its endpoints are adjacent, yet it begins
with a simple path of length three. Since $y_{i-1}\ne y_i$, the
first reversal has the form $e_i=e_{i+1}$ with $1\le i<j$.\leanverifiedat{\leannew}{ShortGirth/TaggedForestGap.lean}{17}

The two edges $h_i,h_{i+1}$ are distinct. Hence step $i+1$
changes some $p\ne e_i$ (changing only $e_i$
would keep the same edge).\leanverifiedat{\leannew}{ShortGirth/TurnChange.lean}{27}
Since this step is at $y_i$, the edge $p$ contains $y_i$. The simple prefix from
$f$ to $y_i$ extends without reversal to $p$, still in a forest
since $i+2\le s+1$. Its length is at least four. Thus $f$ and $p$
cannot have a common neighbour (Figure~\ref{fig:reversal}).\leanverifiedat{\leannew}{ShortGirth/ForestIncidence.lean}{157} Yet $p$
is an intervening change and must meet $f$. Thus all steps are
empty, so the cycle lies in one base copy.\leanverifiedat{\leannew}{ShortGirth/CompleteLocalization.lean}{24}

\head{Short paths}
If a base copy $\sX_a$ is not $s$-closed, take a shortest violating
path $P$ of length $t\le s$. Its endpoints lie in $X_a$ and all
its internal vertices and edges lie outside $\sX_a$, by minimality.
Project $P$ to $\sX$, then lift that walk into $\sX_a$. Erasing
repetitions gives a path $Q$ of length at most $t$ between the
same endpoints, using only the lifted edges of the walk (a shortest
walk in these edges is a path).
Together $P$ and $Q$ give a cycle of length at most $2s$, which must
lie in one base copy. But each edge of $Q$ has the same projection
as some distinct edge of $P$, impossible within one base copy.\leanverifiedat{\leannew}{ShortGirth/BergePathLocalization.lean}{16}
\end{proof}

This proves Lemma~\ref{local} and completes the proof of Theorem~\ref{ramsey}.

\section{From Ramsey families to density}\label{sec:density}

Colour the edges in $D\subseteq E_{\sC}$ red. Give each member of
$\F$ weight $\alpha-x$, where $x$ is the fraction of its edges
that are red. If every edge occurs equally often in $\F$, the mean
weight is $\alpha-\dens_{\sC}(D)$. Now add a fixed bonus for each
all-red member. If the new sum is positive and $\dens_{\sC}(D)\ge\alpha$,
there must be an all-red member. We first show how to preserve
positivity and then how to equalise the edge multiplicities.

\Needspace{7\baselineskip}
\subsection{Greedy selection with weights}

\begin{definition}[Signed weights on non-induced copies]\label{def:weight}
Let $\sB$ be a hypergraph with $E_{\sB}\ne\varnothing$ and let $r\ge1$
be an integer. A \emph{signed weight} (or simply a weight) is an $\Aut(\sB)$-invariant function
$w\colon r^{E_{\sB}}\to\mathbb R$, meaning $w(\lambda\circ\tau)=w(\lambda)$
for all $\lambda\in r^{E_{\sB}}$ and $\tau\in\Aut(\sB)$. For a non-induced copy $\sB'\subseteq\sX$ of $\sB$ and $\chi\colon E_{\sX}\to r$,
put $w(\sB',\chi)=w(\chi\circ\theta)$ for any isomorphism
$\theta\colon\sB\to\sB'$ (so $(\chi\circ\theta)(e)=\chi(\theta[e])$).
A family $\F$ of such copies \emph{has positive $w$-sum} if
\begin{equation}\label{eq:positive}
    \sum_{\sB'\in\F} w(\sB',\chi)>0
    \qquad\text{for every }\chi\colon E_{\sX}\to r .
\end{equation}
\end{definition}

\begin{lemma}[Weighted selection]\label{weighted}
Suppose $|E_{\sB}|\ge2$ and the family $\F$ of a selection problem
has positive sums for a finite list of signed weights. For sufficiently
large $L$ and $|\Omega|$, every $L$-realisation admits a selection
preserving all these positive sums.\leanverifiedat{\leannew}{ShortGirth/CompleteWeightedSelection.lean}{16}
\end{lemma}

We use an exponential potential, a standard device in the method
of conditional expectations (see~\cite{Raghavan}), to extend
the greedy selection argument to weights.

\begin{proof}
If the list of weights is empty, choose any class at each position.
Otherwise write $w_0,\ldots,w_{p-1}$ for the given weights, with
$w_i$ defined on colourings using $r_i$ colours. For $i\in p$, $\psi\colon I\to r_i$ and $j\in q$ put
\[
 b_{i,\psi}(J_j)=\min_{\chi_0|_I=\psi}
                    \sum_{\sB'\in J_j}w_i(\sB',\chi_0).
\]
As in Lemma~\ref{sample}, the minimizing private colourings
fit together, so $\sum_{j\in q}b_{i,\psi}(J_j)>0$.
As a function of $t$, the sum $\sum_j e^{-t b_{i,\psi}(J_j)}$
has value $q$ and negative derivative at zero. There are finitely many pairs $(i,\psi)$,
so we can choose $t>0$ and a common $\rho\in(0,1)$ for which all
these sums are at most $q\rho$.\leanverifiedat{\leannew}{ShortGirth/ExponentialMean.lean}{61}

As in Lemma~\ref{sample}, visit the positions in turn. For each $i$
and shared-edge colouring $\phi$ with $r_i$ colours, let $S_{i,\phi}$
be the sum of the minima of the classes chosen so far, using the
restriction $\psi_a$ of $\phi$ at each visited position $a$.
Instead of counting uncovered colourings, use the potential
\[
             \Phi=\sum_{i,\phi} e^{-tS_{i,\phi}}.
\]
Initially $\Phi\le p\,r^{n|I|/L}$, where $r=\max_i r_i$ and $n=|\Omega|$.
At a new position $a$, choosing $J_j$ multiplies each summand by
$e^{-t b_{i,\psi_a}(J_j)}$. The average of the $q$ possible new potentials
is at most $\rho\Phi$, so choose a class attaining at most this value.
After $n$ steps,
\[
                 \Phi\le p(r^{|I|/L}\rho)^n<1
\]
for sufficiently large $L$ and $n$. Consequently every $S_{i,\phi}>0$.
As $|E_{\sB}|\ge2$, distinct positions give distinct retained members.
Extending any colouring to $\sP$ shows that its weight sum on the
retained family is at least the positive sum of class minima.
\end{proof}

\subsection{Uniform averaging}

\begin{definition}[Edge-uniform family]\label{def:regular}
Let $\sB$ and $\sC$ be hypergraphs with $E_{\sB}\ne\varnothing$. A nonempty
family $\F$ of non-induced copies of $\sB$ covering $\sC$ is \emph{edge-uniform}
if each edge of $\sC$ belongs to the same number $m\ge1$ of members of $\F$.
\end{definition}

For such a family, counting incidences between $D$ and $\F$ in two
ways gives the \emph{uniform averaging} identity\leanverifiedat{\leannew}{ShortGirth/IncidenceAveraging.lean}{62}
\begin{equation}\label{eq:regular}
 \frac1{|\F|}\sum_{\sB'\in\F}\frac{|E_{\sB'}\cap D|}{|E_{\sB}|}
       =\dens_{\sC}(D)
       \qquad\text{for every }D\subseteq E_{\sC}.
\end{equation}
Compare the Euclidean density partite lemma~\cite{HKT}.

\begin{lemma}[Transfer]\label{transfer}
Let $g\ge2$ be an integer and let $\sB$ have at least one edge and
$\girth(\sB)>g$. Suppose a nonempty family $\F_0$ of non-induced
copies of $\sB$ in $\sC_0$ has positive sums for a finite list of
signed weights. Then there is a hypergraph $\sC$ of girth greater
than $g$ covered by an edge-uniform family $\F$ of copies of $\sB$
with positive sums for the same weights. The members of $\F$ are
$(g-1)$-closed and strongly induced, have distinct edge sets, and
any two share at most one edge.
If $\sC_0$ is $k$-partite, so is $\sC$.\leanverifiedat{\leannew}{ShortGirth/TransferFromPattern.lean}{84}
\end{lemma}

\begin{proof}
For $|E_{\sB}|=1$, constant colourings of $\sC_0$ force each weight to be
positive in every colour, so $\sC=\sB$ and $\F=\{\sB\}$ work. Assume
$|E_{\sB}|\ge2$ and replace $\sC_0$ by the union of $\F_0$.
Repeat the initial Cartesian selection and the rounds in the proof
of Theorem~\ref{ramsey}, using Lemma~\ref{weighted} in place of
Lemma~\ref{sample}. At each selection take $\ell_f=L$ on shared
edges and $\ell_f=1$ on private edges. Initially all edges are shared.
In a round, whenever a mark is present, every other edge of a member
containing it is shared, and there is at least one such edge.\leanverifiedat{\leannew}{ShortGirth/QuotientSelectionAvailability.lean}{19}
Thus $|\Omega|\ge L$ at every selection, so choosing $L$ large enough
meets both size requirements of Lemma~\ref{weighted}.\leanverifiedat{\leannew}{ShortGirth/QuotientSelectionAvailability.lean}{37} We obtain
$(\sC_*,\F_*)$ with $\girth(\sC_*)>g$ and
$(g-1)$-closed members pairwise sharing at most one edge.

For uniform averaging, put $m_f=|\{\sB'\in\F_*:f\in E_{\sB'}\}|\ge1$ for
$f\in E_{\sC_*}$, let $m$ be a common multiple of all $m_f$, and apply
Lemma~\ref{local} to $\sC_*$ with $s=g-1$ and $\ell_f=m/m_f$
(or Definition~\ref{def:cartesian} when $g\le3$), keeping
$\F_{**}=\{\sB'_a:a\in\Omega,\ \sB'\in\F_*\}$ on $\sP$. As
$|E_{\sB}|\ge2$ and distinct positions share at most one edge, distinct
positions produce distinct members.\leanverifiedat{\leannew}{ShortGirth/FiniteRealization.lean}{65}
An edge projecting to $f$ occurs at $\ell_f$ positions and belongs
to $m_f$ members at each, hence to $\ell_f m_f=m$ members in all.\leanverifiedat{\leannew}{ShortGirth/UniformLiftedFamily.lean}{45}
Summing over the positions preserves positivity. By
Lemma~\ref{local}(2), $\girth(\sP)>g$ and each base copy is
$(g-1)$-closed, so its members are $(g-1)$-closed by transitivity. Pulling
back any $k$-partition of $\sC_0$ along the composed projections keeps
$\sP$ $k$-partite. Apply the isolated-vertex replacement from
Section~\ref{sec:prelim} to obtain $(\sC,\F)$, placing the fresh
vertices in arbitrary parts when applicable.
\end{proof}

\begin{proof}[Proof of Theorem~\ref{main}]
Since $\pi(\sB)\ge0$, we have $\alpha>0$. Choose $N_0\ge|B|$ with
$\ex(N_0,\sB)/\binom{N_0}{k}<\alpha$.
By Ramsey's theorem~\cite{Ramsey}, in a sufficiently large complete
hypergraph $\sC_0$ on $N\ge N_0$ vertices the family $\F_0$ of all
non-induced copies of $\sB$ is $r$-Ramsey. By subset averaging,
$\ex(N,\sB)/\binom{N}{k}<\alpha$. By symmetry $\F_0$ is edge-uniform.
Put $m=|\F_0|$ and use two weights: $w_0(\lambda)=\ind_{\lambda\text{ constant}}$
on $r^{E_{\sB}}$, and
$w_1(\lambda)=\alpha-x(\lambda)+m\,\ind_{x(\lambda)=1}$ on $2^{E_{\sB}}$,
where $x(\lambda)=|\lambda^{-1}(\{1\})|/|E_{\sB}|$.

The sum of $w_0$ on $\F_0$ is positive by the Ramsey property.
For $D=\chi^{-1}(\{1\})\subseteq E_{\sC_0}$, uniform averaging gives
\[
 \frac1m\sum_{\sB'\in\F_0}w_1(\sB',\chi)
 =\alpha-\dens_{\sC_0}(D)
   +|\{\sB'\in\F_0:E_{\sB'}\subseteq D\}|.
\]
If $D$ contains a member, the right-hand side is at least $\alpha$.
Otherwise $\dens_{\sC_0}(D)\le\ex(N,\sB)/\binom{N}{k}<\alpha$.
Thus both sums are positive.\leanverifiedat{\leannew}{ShortGirth/InitialDensityWeight.lean}{18}

Apply Lemma~\ref{transfer} to $w_0,w_1$. Positivity for $w_0$ gives~(1).
If $D\subseteq E_{\sC}$ contains no member of $\F$, all bonuses vanish,
so by~\eqref{eq:regular} the mean of $w_1$ is
$\alpha-\dens_{\sC}(D)>0$. This gives~(2).
\end{proof}

\begin{remark}[Preserving minimum averages]\label{rem:averages}
Fix $g,\sB,\sC_0,\F_0$ as in Lemma~\ref{transfer}. For each weight
$w_i$ in an arbitrary finite list, let $m_i$ be its minimum mean
on $\F_0$ over all colourings. Given $\varepsilon>0$, apply the
lemma to the weights $w_i-m_i+\varepsilon$. The minimum mean
of each $w_i$ on $\F$ is then greater than $m_i-\varepsilon$.
For the indicator of a monochromatic copy this preserves a lower
bound on the proportion of monochromatic members up to an arbitrarily
small error. As in the sparse incomparability lemma~\cite{NZ,Kun},
we increase the girth while preserving colouring constraints.
Here the constraints concern averages over a specified family of copies.
\end{remark}

\begin{remark}[Colourings of substructures]
An extension of the girth Ramsey theorem and its density strengthening
to colourings of appropriately closed copies of substructures will
appear in joint work with Mat\v ej Kone\v cn\'y, currently in preparation.
For larger substructures, allowing arbitrary induced copies can
already cause the Ramsey assertion to fail. In any graph of girth
greater than five, colour pairs of non-adjacent vertices red if their
distance is two and blue otherwise. Every copy of the four-vertex path $P_4$
contains a red pair and a blue pair (its endpoints have distance three).
Thus no copy of $P_4$ is monochromatic. The red pairs are precisely
the non-adjacent pairs that are not $2$-closed.
\end{remark}

\section{Sharpness and supersaturation}\label{sec:apps}

\subsection{Sharpness of the path-closure bound}\label{sec:sharp}

\begin{lemma}[Strict Tur\'an density bound]\label{lem:gap}
For every $k$-uniform hypergraph $\sB$ with $b=|E_{\sB}|\ge2$, we have
$\pi(\sB)<1-1/b$.\leanverifiedat{\leannew}{ShortGirth/StrictDensityGap.lean}{83}
\end{lemma}

\begin{proof}
Choose $N\ge|B|$ so that the complete hypergraph $\sC_0$ on $N$ vertices
has a $2$-Ramsey family $\F_0$ of all non-induced copies of $\sB$.
Let $D\subseteq E_{\sC_0}$ be $\sB$-free of size $\ex(N,\sB)$.
Every member of $\F_0$ meets $E_{\sC_0}\setminus D$ in at least one
edge, and at least one member has all $b\ge2$ edges in
$E_{\sC_0}\setminus D$, so~\eqref{eq:regular} gives
$1-\ex(N,\sB)/\binom{N}{k}>1/b$.
\end{proof}

\begin{example}[Loose cycles and sharpness of $(g-1)$-closure]\label{ex:loose}
Let $g\ge2$ be an integer and let $\sB$ be the $k$-uniform \emph{loose
$(g+1)$-cycle}, consisting of $g+1$ edges $e_0,\ldots,e_g$ on
$B=\bigcup_{i\in g+1}e_i$ meeting only in $g+1$ distinct junction
vertices $x_i\in e_i\cap e_{i+1}$ (indices modulo $g+1$). Any cycle in $\sB$ must use both junctions of
each of its edges, so $\girth(\sB)=g+1>g$, and $\pi(\sB)<g/(g+1)$ by
Lemma~\ref{lem:gap}. In any hypergraph $\sC$ with at least one edge, two $g$-closed copies
$\sB_1,\sB_2\subseteq\sC$ of $\sB$ sharing an edge $e$ coincide, since
$E_{\sB_2}\setminus\{e\}$ forms a path of length $g$ between two
vertices of $e\subseteq B_1$ and hence lies in $E_{\sB_1}$ (and $\sB$ has
no isolated vertices). Colour one edge of each such copy red and all
other edges blue. Neither colour contains a copy of $\sB$ that is
$g$-closed in $\sC$, while the blue set has density at least
$g/(g+1)>\pi(\sB)$.\leanverifiedat{\leannew}{ShortGirth/LooseCycleSharpness.lean}{15}
\end{example}

\subsection{Counting distinct copies}\label{sec:super}

We transfer supersaturation bounds~\cite{ES} from dense partite
hypergraphs to hypergraphs of large girth.

For a nonempty family $\F$ of non-induced copies of $\sB$ in $\sX$ with
$E_{\sB}\ne\varnothing$ and $D\subseteq E_{\sX}$, put
\[
  d_{\sX,\F}(D)=\frac{1}{|\F|}\sum_{\sB'\in\F}\frac{|E_{\sB'}\cap D|}{|E_{\sB}|}
  \qquad\text{and}\qquad
  p_{\sX,\F}(D)=\frac{|\{\sB'\in\F:E_{\sB'}\subseteq D\}|}{|\F|}.
\]

\begin{corollary}[Convex density profiles]\label{convex}
Let $g\ge2$ be an integer, let $\sB$ be a hypergraph with
$E_{\sB}\ne\varnothing$ and $\girth(\sB)>g$, let $\F_0$ be a nonempty family
of non-induced copies of $\sB$ in a hypergraph $\sC_0$, and let $F\colon[0,1]\to\mathbb R$
be convex with $p_{\sC_0,\F_0}(D)\ge F(d_{\sC_0,\F_0}(D))$ for every
$D\subseteq E_{\sC_0}$. For every $\varepsilon>0$, Lemma~\ref{transfer}
yields $(\sC,\F)$ also satisfying\leanverifiedat{\leannew}{ShortGirth/ConvexProfileTransfer.lean}{37}
\[
  p_{\sC,\F}(D)\ge F(\dens_{\sC}(D))-\varepsilon
                \qquad\text{for every }D\subseteq E_{\sC}.
\]
\end{corollary}

\begin{proof}
Put $h=|\F_0||E_{\sB}|$, so $d_{\sC_0,\F_0}(D)\in\{j/h:0\le j\le h\}$
for all $D\subseteq E_{\sC_0}$. For $1\le i\le h$, let $l_i$ be the
affine function agreeing with $F$ at $(i-1)/h$ and $i/h$.
By convexity, $l_i\le F$ at all grid points and $l_i\ge F$ on
$[(i-1)/h,i/h]$. For a two-colouring $\lambda$ with fraction $x$
of edges coloured $1$, put
$w_i(\lambda)=\ind_{\lambda\equiv1}-l_i(x)+\varepsilon$.
Since $l_i$ is affine, the mean of $w_i$ on $\F_0$ is
$p_{\sC_0,\F_0}(D)-l_i(d_{\sC_0,\F_0}(D))+\varepsilon>0$,
where $D$ is the set of edges coloured $1$. Apply
Lemma~\ref{transfer} to these $h$ weights. For $D\subseteq E_{\sC}$,
choose $i$ with $\dens_{\sC}(D)\in[(i-1)/h,i/h]$ and use~\eqref{eq:regular}.
\end{proof}

\begin{corollary}[Partite supersaturation]\label{box}
Let $g\ge2$ be an integer and let $\sB$ be a $k$-partite hypergraph with
$E_{\sB}\ne\varnothing$ and $\girth(\sB)>g$, whose non-isolated vertices
have parts of sizes $n_0,\ldots,n_{k-1}\ge1$. For every $\varepsilon>0$
there exist a $k$-partite hypergraph $\sC$ with $E_{\sC}\ne\varnothing$
and $\girth(\sC)>g$ and an edge-uniform family $\F$ of $(g-1)$-closed
and strongly induced copies of $\sB$ covering $\sC$, with pairwise
distinct edge sets and any two sharing at most one edge, such that\leanverifiedat{\leannew}{ShortGirth/PartiteWitness.lean}{37}
\[
 p_{\sC,\F}(D)\ge \dens_{\sC}(D)^{n_0\cdots n_{k-1}}-\varepsilon
           \qquad\text{for every }D\subseteq E_{\sC}.
\]
\end{corollary}

\begin{proof}
Set aside the isolated vertices of $\sB$. Take $\sC_0$ complete
$k$-partite with parts $V_0,\ldots,V_{k-1}$ of size
$n\ge\max_i n_i$, where $\sum_i\binom{n_i}{2}/n\le\varepsilon/2$.
Write $d=\dens_{\sC_0}(D)$ for $D\subseteq E_{\sC_0}$.

In each $V_i$ choose an ordered list of $n_i$ vertices, allowing
repetitions. At least a fraction $d^{n_0\cdots n_{k-1}}$ of the
choices have every transversal in $D$ (see~\cite{Erd64}).
Indeed, start with lists of length one, when the fraction is $d$.
Lengthen one list at a time. With the other lists fixed, if a
fraction $x$ of the vertices of $V_i$ work, then a fraction $x^{n_i}$
of the lists work. By convexity the mean of $x^{n_i}$ is at least
the $n_i$-th power of the mean of $x$.

Each pair of entries in one list agrees in a fraction $1/n$ of
the choices. Discarding all choices with repetitions therefore
costs at most $\varepsilon/2$ of the total. Thus at least a fraction
$d^{n_0\cdots n_{k-1}}-\varepsilon/2$ of the part-preserving injections
send $E_{\sB}$ into $D$.

Let $\F_0$ consist of the images of $\sB$ under \emph{all}
part-preserving injections. By symmetry $\F_0$ is edge-uniform.
Each copy arises from equally many injections, one per part-preserving
automorphism of $\sB$. Apply Corollary~\ref{convex} with
$F(x)=x^{n_0\cdots n_{k-1}}-\varepsilon/2$ and error $\varepsilon/2$,
then restore the isolated vertices, common to all copies.
\end{proof}

\begin{remark}[Counting distinct copies and Sidorenko inequalities]\label{rem:distinct}
In Corollary~\ref{box}, double counting gives $|\F|\ge|E_{\sC}|/|E_{\sB}|$,
so every $D\subseteq E_{\sC}$ contains at least
$(\dens_{\sC}(D)^{n_0\cdots n_{k-1}}-\varepsilon)|E_{\sC}|/|E_{\sB}|$
distinct $(g-1)$-closed and strongly induced copies of $\sB$.\leanverifiedat{\leannew}{ShortGirth/PartiteProfileWitness.lean}{87}
More generally, let $B_i$ be the $i$th part of $\sB$ after deleting its
isolated vertices. Suppose that $p\ge1$ is real and that, for arbitrarily
large $n$, the complete $k$-partite hypergraph $\sC_0$ with parts $V_i$
of size $n$ has the following property: for every edge set $D$ of density
$d$, at least a fraction $d^p$ of the part-preserving maps
in $\prod_{i\in k}V_i^{B_i}$ are homomorphisms into $(C_0,D)$.
Then Corollary~\ref{box} and the count above hold with exponent $p$.\leanverifiedat{\leannew}{ShortGirth/RealExponentTransfer.lean}{88}
In particular, one can take $p=|E_{\sB}|$ for bipartite graphs satisfying
the part-preserving Sidorenko inequality.
\end{remark}

\begin{example}[Even cycles]\label{ex:hexagon}
For the $2m$-cycle $C_{2m}$ ($m\ge2$), the classical Sidorenko
inequality for even cycles (see~\cite{Sid93}) gives exponent $2m$ in
its part-preserving form, improving $3\cdot3=9$ to $6$ for $C_6$.
We include a direct walk-counting proof for completeness. Let
$V_0,V_1$ be disjoint $n$-vertex sets ($n\ge2m$) and let $D$ have
$dn^2$ edges between them ($d>0$; $d=0$ is trivial). Let $W_j$ count
walks of length $2j$ in $D$ starting in $V_0$, and let $a_i(v)$ count
walks of length $i$ from $V_0$ to $v$. Then $W_0=n$,
$W_1=\sum_{v\in V_1}\deg_D(v)^2\ge n(dn)^2$, and splitting walks of
length $2j$ at step $j$ or step $j-1$ gives $W_j=\sum_v a_j(v)^2$ and,
by Cauchy--Schwarz,
\[
  W_j^2=\Bigl(\sum_v a_{j-1}(v)a_{j+1}(v)\Bigr)^2\le W_{j-1}W_{j+1}.
\]
Since $D$ is nonempty, every $W_j$ is positive. Thus
$W_j/W_{j-1}\ge W_1/W_0\ge(dn)^2$ and $W_m\ge n(dn)^{2m}$. At each
midpoint $v$, Cauchy--Schwarz over the starting vertex in $V_0$ gives at
least $a_m(v)^2/n$ closed walks, totalling at least $W_m/n$. Thus there
are at least $d^{2m}n^{2m}$ part-preserving homomorphisms of $C_{2m}$
into $D$.\leanverifiedat{\leannew}{ShortGirth/EvenCycleChoices.lean}{122}
By Remark~\ref{rem:distinct} with $g=2m-1$, for every
$\varepsilon>0$ there exist a bipartite graph $\sC$ of girth $2m$ and an
edge-uniform family $\F$ of distinct $(2m-2)$-closed copies of $C_{2m}$
covering $\sC$, any two sharing at most one edge, with
$p_{\sC,\F}(D)\ge\dens_{\sC}(D)^{2m}-\varepsilon$ for every
$D\subseteq E_{\sC}$.\leanverifiedat{\leannew}{ShortGirth/EvenCycleWitness.lean}{170}
\end{example}

\begin{remark}[Optimality of the supersaturation exponent]\label{rem:exponent}
For any hypergraph $\sB$ with $b=|E_{\sB}|\ge2$ and any nonempty family $\F$ of
non-induced copies of $\sB$ in a hypergraph $\sC$, averaging over all
$2^{|E_{\sC}|}$ subsets $D\subseteq E_{\sC}$ gives mean $1/2$ for
$\dens_{\sC}(D)$ and mean $2^{-b}$ for $p_{\sC,\F}(D)$. For any
$0<\tau<b$, put $q=\max\{1,\tau\}<b$; then
$\dens_{\sC}(D)^\tau\ge\dens_{\sC}(D)^q$, and convexity gives mean at
least $2^{-q}$ for $\dens_{\sC}(D)^q$, so some $D\subseteq E_{\sC}$
satisfies $\dens_{\sC}(D)^\tau-p_{\sC,\F}(D)\ge 2^{-q}-2^{-b}>0$
independently of $\sC$ and $\F$.\leanverifiedat{\leannew}{ShortGirth/ExponentObstruction.lean}{230}
\end{remark}

\Needspace{5\baselineskip}
\section*{Use of AI tools}
The project started as an effort to reorganize Reiher and R\"odl's proof
using the notion of structures with relations and functions, and to
identify invariants making it possible to construct a proof bypassing the
partite construction. ChatGPT~5.5 was used interactively to organize the
notes and experiment with the proof structure. Later the constructions
were compared with constructions of EPPA, which led to the identification
of the averaging technique; ChatGPT~6.2 Sol and Astra were used to
experiment with the proof structure. Once the authors identified the
correspondence with density results, ChatGPT~6.2 Sol was used to
reorganize the proof and ChatGPT Astra~6.3 to simplify the result.
ChatGPT~6.2 Terra was used to produce the Lean validation and figures.
ChatGPT also assisted in simplifying localization using chains of cyclic
permutations and in reorganizing the selection arguments. Gemini Carbon
was used to improve the presentation and for proofreading. The authors
take full responsibility for the content of the paper.

\bibliographystyle{alpha}
\bibliography{density-girth}

\end{document}